\documentclass[11pt]{article}
\usepackage{mathtools}
\usepackage[colorlinks=true,linkcolor=blue,citecolor=blue,urlcolor=blue]{hyperref}
\usepackage[utf8]{inputenc}
\usepackage{amssymb,amsmath,amsfonts,eucal,mathrsfs,amsthm}
\usepackage[colorinlistoftodos]{todonotes}
\usepackage{xcolor}
\usepackage{enumitem}
\usepackage{accents}
\newtheorem{theorem}{Theorem}
\newtheorem{proposition}[theorem]{Proposition}
\newtheorem{lemma}[theorem]{Lemma}

\newtheorem{corollary}[theorem]{Corollary}

\newtheorem{remark}[theorem]{Remark}

\newtheorem{example}[theorem]{Example}

\theoremstyle{definition}
\newcommand{\R}{\mathbb{R}}

\newcommand{\Sf}{\mathbb{S}}

\newcommand{\spa}{\operatorname{span}}

\newcommand{\Ric}{\mbox{Ric}}

\newcommand{\Hom}{\mbox{Hom}}
\newcommand{\tr}{\operatorname{tr}}
\renewcommand{\o}{\omega}

\def\<{{\langle}}
\def\>{{\rangle}}
\def\B{\mathcal{B}}

\def\CP{\mathord{\mathbb C}\mathord{P}}

\def\n{\nabla}

\def\a{\alpha}

\def\be{\begin{equation}}
\def\ee{\end{equation}}

\begin{document}

\title{Topology and geometry of sharply pinched submanifolds}

\author{Theodoros Vlachos}
\date{}
\maketitle

\renewcommand{\thefootnote}{\fnsymbol{footnote}} 
\footnotetext{\emph{2020 Mathematics Subject Classification.} 53C40, 53C42.} 
\renewcommand{\thefootnote}{\arabic{footnote}} 

\renewcommand{\thefootnote}{\fnsymbol{footnote}} 
\footnotetext{\emph{Keywords and phrases.} Pinching, 
squared norm of the second fundamental form, mean curvature, 
curvature operator, Betti numbers, 
Bochner--Weitzenb\"ock operator, holonomy, 
principal normal, relative nullity.} 
\renewcommand{\thefootnote}{\arabic{footnote}}

\begin{abstract}
We investigate the geometric and topological rigidity
of compact submanifolds of arbitrary codimension in
Riemannian manifolds whose curvature operator is bounded
below by a nonnegative constant, under a sharp pinching
condition involving the second fundamental form and the
mean curvature. Allowing equality in the pinching
condition, we prove in dimensions at least five that
either the Betti numbers in a prescribed range of
intermediate dimensions vanish or equality holds
everywhere and the submanifold has nonnegative curvature
operator. In the latter case, unless the immersion is 
totally geodesic, the nonzero Betti numbers in 
this range are confined to a unique pair of 
complementary degrees and equal one, except 
possibly in the middle dimension, where the value 
two is also possible. In this non-totally geodesic 
case, the universal cover splits isometrically 
into two factors whose tangent spaces project 
onto the principal normal spaces at every 
nonumbilical point. 
A key ingredient is the characterization of the lowest
eigenspace of the extrinsic part of the
Bochner--Weitzenb\"ock operator in the equality case.
We also extend the sphere theorem of Shiohama and Xu
to ambient manifolds that need not be space forms,
establish the optimality of the pinching bound, and
construct examples demonstrating the limitations of
extrinsic rigidity.
\end{abstract}


\section{Introduction}

Pinching conditions on curvature play a central role 
in understanding the interplay between the geometry 
and topology of Riemannian manifolds. In submanifold 
theory, bounds on extrinsic invariants, such as the 
norm of the second fundamental form and the mean 
curvature, often impose strong restrictions on the 
intrinsic geometry and topology of the underlying 
manifold. A natural problem is to determine which 
rigidity properties remain valid when the pinching 
inequality is no longer assumed to be strict. 

The study of extrinsic curvature pinching has its 
origins in the work of Simons \cite{Sim} on minimal 
submanifolds of spheres and in the rigidity theorem 
of Chern, do Carmo, and Kobayashi \cite{CdCK}. 
Subsequent developments have focused primarily on 
submanifolds of space forms; see, for instance, 
\cite{font,HW,a,OV,p,SX,v3,v4,Xu,XGu,XG} 
and the references therein. 

The aim of this paper is to investigate the geometric 
and topological rigidity of isometric immersions 
$f\colon M^n\to\bar M^{n+m}$ of compact Riemannian 
manifolds of dimension $n\geq4$ and arbitrary 
codimension under a sharp extrinsic curvature 
pinching condition. We assume only that the 
curvature operator of the ambient manifold is 
bounded below by a nonnegative constant $c$, 
without requiring constant sectional curvature 
or local symmetry. Our pinching condition is 
\begin{equation}\label{1}
S\leq a(n,k,H,c),
\tag{$*$}
\end{equation}
where $S=\|\a_f\|^2$ is the squared norm of the 
second fundamental form 
$\a_f\colon TM\times TM\to N_fM$, 
with $N_fM$ denoting the normal bundle, and 
$H=\|\mathcal H_f\|$ is the mean curvature function. 
Here 
$
\mathcal H_f=\frac{1}{n}\operatorname{tr}\a_f
$
is the mean curvature vector field. 
For each integer $1\leq k\leq n/2$, the function 
$a$ is defined by 
\[
a(n,k,t,c)
=nc+\frac{n^3t^2}{2k(n-k)}
-\frac{n(n-2k)}{2k(n-k)}t
\sqrt{n^2t^2+4ck(n-k)},
\qquad t,c\geq0.
\]
Observe that \eqref{1} is invariant under homothetic 
rescaling of the metrics, with the corresponding 
rescaling of $c$. 

In the space-form setting, the pinching condition 
\eqref{1} has been studied primarily for $k=1$ (see, e.g., 
\cite{adc,WXia,Xu,XG,ZZ}). Shiohama and Xu \cite{SX} 
proved that compact submanifolds of space forms of 
nonnegative curvature are homeomorphic to a sphere 
if \eqref{1} holds strictly at every point for $k=1$. 
In \cite{V2}, a homology vanishing result was established 
for submanifolds of space forms of nonnegative curvature 
satisfying the strict counterpart of \eqref{1}. 
The argument relied on the nonexistence of stable 
currents under suitable bounds on the second 
fundamental form, as established by Lawson and Simons 
\cite{LS}. 

Howard and Wei \cite{HW} investigated the strict 
pinching inequalities 
\[
S<2kc+\frac{n^2H^2}{n-k},
\qquad 1\leq k\leq n/2,
\]
and obtained topological restrictions through the 
nonexistence of stable currents or stable submanifolds 
of dimension $k$ in the space form setting. 
It is worth emphasizing that 
\[
a(n,k,H,c)\geq 2kc+\frac{n^2H^2}{n-k},
\]
with equality if and only if $c=0$ or $n=2k$. 
Thus, when $c>0$ and $k<n/2$, the strict 
counterpart of \eqref{1} is less 
restrictive than the corresponding 
Howard--Wei pinching condition. 
Furthermore, the bound in \eqref{1} is sharp 
for the associated homology vanishing problem 
in the space-form setting. 

In our recent work \cite{v3,v4}, we studied the 
geometric and topological rigidity of $n$-dimensional 
submanifolds of space forms, $n\geq4$, under 
the pinching condition \eqref{1}, without 
assuming strictness or imposing additional 
restrictions on the mean curvature. 
Among other results, we established rigidity 
theorems showing that the pinching condition 
either forces the vanishing of homology in certain 
intermediate dimensions or determines the 
submanifold up to congruence within an explicitly 
described class of immersions. 

To the best of our knowledge, the only previous 
results concerning submanifolds of general 
Riemannian manifolds satisfying \eqref{1} are 
those established in \cite{cuisun1,OV}, where 
Betti number estimates were obtained by means 
of Bochner techniques. 
Related pinching problems in complex and 
quaternionic projective spaces, in K\"ahler 
manifolds, and in more general ambient manifolds 
were investigated in \cite{cuisun,LXZ,ps,ss1,ss2,v5}, 
primarily in connection with sphere theorems. 

The main contribution of the present paper is to 
show that strong geometric and topological rigidity 
persists under the sharp pinching condition 
\eqref{1} in a substantially more general ambient 
setting, even when equality is allowed. 
Going beyond Betti number estimates, we establish 
precise restrictions on the intrinsic geometry 
of the submanifold and the extrinsic structure 
of the immersion whenever the expected vanishing 
of the intermediate Betti numbers fails. 

Condition \eqref{1} implies that the 
Bochner--Weitzenb\"ock operator $\mathcal B^{[p]}$ 
acting on $p$-forms is positive semidefinite for every 
integer $k\leq p\leq n-k$. 
Consequently, harmonic forms in these degrees are 
parallel, and the existence of a nonzero such form 
forces equality in the pinching condition everywhere. 

A key ingredient in our approach is the detailed
analysis of the equality case in the algebraic
estimate for the extrinsic part of the
Bochner--Weitzenb\"ock operator, including the
characterization of its lowest eigenspace.
This characterization links the algebraic
structure of parallel differential forms to
the second fundamental form and enables us,
through holonomy arguments and the de Rham
decomposition theorem, to establish global
Riemannian product decompositions.
The proofs also rely on global results concerning
manifolds with nonnegative curvature operator.

For $n\geq5$, we prove that either all the Betti
numbers in the range $k\leq i\leq n-k$ vanish
or equality holds in \eqref{1} everywhere and
the submanifold has nonnegative curvature operator.
In the latter case, if the immersion is not totally
geodesic, the nonzero Betti numbers in this range
are confined to a unique pair of complementary
degrees. Each of these Betti numbers equals one,
except possibly in the middle dimension, where
it may equal two.
Furthermore, the universal cover splits
isometrically into two factors whose tangent
spaces project onto the principal normal spaces
of the immersion at every nonumbilical point.
The geometry of these factors is further restricted
according to whether $c=0$ or $c>0$.
In the totally geodesic case, we describe the
geometry of the irreducible de Rham factors
of the universal cover.

Before stating our main theorem, we recall that 
a vector $\delta\in N_fM(x)$ is called a principal 
normal of $f$ at $x$ if the subspace 
\[
E_\delta(x)
=
\left\{
X\in T_xM:
\a_f(X,Y)=\langle X,Y\rangle\delta
\quad\text{for all}\quad Y\in T_xM
\right\}
\]
is nontrivial (see, for instance, \cite{DT}). 
The dimension of $E_\delta(x)$ is called the 
multiplicity of $\delta$. 
The relative nullity subspace of $f$ at $x$ is 
defined by 
\[
\mathcal D_f(x)
=
\left\{
X\in T_xM:
\a_f(X,Y)=0
\quad\text{for all}\quad Y\in T_xM
\right\}.
\]
Throughout the paper, all manifolds are 
assumed to be connected. 

Our main result is the following. 

\begin{theorem}\label{n5} 
Let $f\colon M^n\to\bar M^{n+m}$, $n\geq5$, 
be an isometric immersion of a compact, 
oriented Riemannian manifold. Suppose 
that \eqref{1} holds at every point 
for some integer $1\leq k\leq n/2$, where 
$c\geq0$ is a lower bound for the curvature 
operator of $\bar M^{n+m}$. 
Then one of the following alternatives holds: 
\begin{enumerate}[
label=(\roman*),
topsep=1pt,
itemsep=0.2ex,
leftmargin=*,
partopsep=0.2ex,
parsep=0.2ex
]

\item The Betti numbers satisfy $b_i(M^n)=0$ 
for all $k\leq i\leq n-k$. 

\item The immersion $f$ is totally geodesic, 
$c=0$, and the universal cover $\tilde M^n$ 
of $M^n$ is isometric to a Riemannian product 
\[
(\R^{n_0},g_0)\times
(N_1^{n_1},g_1)\times\cdots\times(N_r^{n_r},g_r),
\]
where $n_0$ and $r$ are nonnegative integers, 
$g_0$ is the Euclidean metric, and each 
$(N_i,g_i)$ is a compact, simply connected, 
irreducible Riemannian manifold of dimension 
$n_i\geq2$ with nonnegative curvature operator. 

\item The immersion $f$ is not totally geodesic, 
and there exists a unique integer 
$k\leq\ell\leq n/2$ such that $b_\ell(M^n)>0$, 
\[
b_i(M^n)=0,\qquad
i\in\{k,\ldots,n-k\}\smallsetminus\{\ell,n-\ell\},
\]
and $b_\ell(M^n)=1$ if $\ell<n/2$, whereas 
$b_\ell(M^n)\in\{1,2\}$ if $\ell=n/2$, 
with $b_\ell(M^n)=2$ whenever 
$\ell=n/2$ is odd. 
Moreover, the universal cover $\tilde M^n$ is 
isometric to a Riemannian product 
$
(N_1^\ell,g_1)\times(N_2^{n-\ell},g_2)
$
of complete, simply connected Riemannian 
manifolds with nonnegative curvature operator. 
At every nonumbilical point there exist two 
distinct principal normals $\delta_1$ and 
$\delta_2$ of multiplicities $\ell$ and $n-\ell$, 
respectively, such that, at each lift of the point 
and after a suitable labeling, 
\[
\pi_*(TN_i)=E_{\delta_i},\quad i=1,2,
\qquad
\langle\delta_1,\delta_2\rangle=-c,
\]
where $\pi\colon\tilde M^n\to M^n$ is the 
universal covering map. Furthermore: 
\begin{enumerate}[
label=(\alph*),
leftmargin=*,
itemsep=0.2ex,
partopsep=0.2ex,
parsep=0.2ex
]

\item If $c=0$, then $\ell=k$ and at least one 
factor is compact, irreducible, and has positive 
curvature operator at some point. 
If $k<n/2$, then $N_2$ is such a factor and, 
at every nonumbilical point, 
$\delta_1=0$ and 
$\delta_2=\frac{n}{n-k}\mathcal H_f$.

\item If $c>0$, then $f$ is nowhere umbilical. 
Every factor of dimension at least two is compact, 
has curvature operator bounded below by $c$, 
and is diffeomorphic to a sphere. 
If $\ell=1$, then $N_1$ is isometric to $\R$. 
If $\ell>k$, then $f$ is minimal and $S=nc$. 
\end{enumerate}
\end{enumerate}

In alternatives~$(ii)$ and~$(iii)$, equality holds 
in \eqref{1} everywhere and $M^n$ has nonnegative
curvature operator. Moreover, every compact 
irreducible de Rham factor of $\tilde M^n$ is 
either an irreducible symmetric 
space, a Riemannian manifold diffeomorphic to a 
sphere, or a K\"ahler manifold biholomorphic to 
a complex projective space. 
\end{theorem}

The four-dimensional case exhibits additional 
phenomena related to the special algebraic structure 
of two-forms and was investigated separately 
in \cite[Theorem~2]{v6}. 
Together, Theorem~\ref{n5} and \cite[Theorem~2]{v6} 
provide a description of the intrinsic geometry, 
topology, and extrinsic structure of submanifolds 
satisfying \eqref{1} without requiring the ambient 
manifold to be a space form. 

In Section~5, we establish the pointwise optimality 
of the upper bound $a(n,k,H,c)$ among pinching 
bounds depending only on $n$, $k$, $H$, and $c$ 
that ensure the vanishing of the Betti numbers 
in the range $k\leq i\leq n-k$ under strict pinching. 
In particular, we construct examples of geometrically 
distinct submanifolds satisfying \eqref{1} in 
ambient manifolds that need not be space forms, 
some of which attain equality. 
These examples demonstrate that the rigidity 
conclusions of our main results cannot, in general, 
be strengthened to extrinsic rigidity statements. 

As a consequence of our results, we obtain the 
following extension of the sphere theorem of 
Shiohama and Xu \cite{SX} to the case where the 
ambient manifold need not be a space form. 

\begin{corollary}\label{cor} 
Let $f\colon M^n\to\bar M^{n+m}$, $n\geq4$, 
be an isometric immersion of a complete, 
oriented Riemannian manifold. Suppose that 
$$
\sup_{M^n}\left(S-a(n,1,H,c)\right)<0,
$$
where $c\geq0$ is a lower bound for the 
curvature operator of $\bar M^{n+m}$. 
Then the following assertions hold: 
\begin{enumerate}[
label=(\roman*),
topsep=1pt,
itemsep=0.2ex,
leftmargin=*,
partopsep=0.2ex,
parsep=0.2ex
]

\item If $n\geq5$, then $M^n$ is a rational 
homology sphere and is simply connected if 
$n$ is even. If $c=0$, then $M^n$ is 
diffeomorphic to a spherical space form, 
and in particular to $\Sf^n$ if $n$ is even. 

\item If $n=4$, then $M^n$ is diffeomorphic 
to $\Sf^4$. 
\end{enumerate}
\end{corollary}

We also obtain the following extension of 
\cite[Theorem 7]{HW} to the same setting. 

\begin{corollary}\label{cor1}
Let $f\colon M^n\to\bar M^{n+m}$, $n\geq5$, 
be an isometric immersion of a compact, 
oriented Riemannian manifold. Suppose that 
\be\label{2}
S\leq 2kc+\frac{n^2H^2}{n-k}
\ee
holds at every point for some integer
$2\leq k\leq n/2$, where $c\geq0$ is a 
lower bound for the curvature operator of 
$\bar M^{n+m}$. 
Then one of the following alternatives holds: 
\begin{enumerate}[
label=(\roman*),
topsep=1pt,
itemsep=0.2ex,
leftmargin=*,
partopsep=0.2ex,
parsep=0.2ex
]

\item The Betti numbers satisfy $b_i(M^n)=0$ 
for all $k\leq i\leq n-k$. 

\item Equality holds in \eqref{2} at every point, 
and either $c=0$ or $k=n/2$. Moreover, the 
submanifold falls into one of the 
configurations described in parts $(ii)$ 
and $(iii)$ of Theorem~\ref{n5}. 
\end{enumerate} 
\end{corollary}

The paper is organized as follows. 
Section~2 develops the algebraic preliminaries 
and establishes the auxiliary results underlying 
the analysis of the equality cases. 
Section~3 recalls basic facts concerning 
the curvature operator and the Bochner--Weitzenb\"ock 
operator and establishes sharp estimates for the 
latter on submanifolds satisfying \eqref{1}, 
together with a characterization of its lowest 
eigenspace in the equality case. 
Section~4 contains the proofs of 
Theorem~\ref{n5} and Corollaries~\ref{cor} 
and~\ref{cor1}. 
Finally, Section~5 presents examples and 
discusses the optimality of the pinching bound. 

\section{Algebraic preliminaries and auxiliary results} 

\subsection{An estimate for self-adjoint endomorphisms}

In this subsection, we establish some algebraic results 
inspired by the ideas developed by Savo \cite{Savo}. 

Let $V$ be a real $n$-dimensional vector space, 
$n\geq3$, equipped with a positive definite inner 
product $\langle\cdot,\cdot\rangle$. We denote by 
$\mathrm{Sym}(V)$ the vector space of self-adjoint 
endomorphisms of $V$. 

For each integer $1\leq p\leq n-1$, let $I_p$ denote 
the set of $p$-multi-indices 
\[
I_p=\left\{(i_1,\dots,i_p):
1\leq i_1<\cdots<i_p\leq n\right\}.
\]
Given $A\in\mathrm{Sym}(V)$ with eigenvalues 
$k_1,\dots,k_n$, the $p$-\emph{algebraic curvature} 
of $A$ associated with $a=(i_1,\dots,i_p)\in I_p$ 
is defined by 
\[
K_a=k_{i_1}+\cdots+k_{i_p}.
\]

Let $\Lambda^p V^*$ denote the $\binom np$-dimensional 
vector space of alternating $p$-forms on $V$, equipped 
with the inner product induced by that of $V$. 
To each $A\in\mathrm{Sym}(V)$, we associate the 
endomorphism 
$T_A^{[p]}\in\mathrm{Sym}(\Lambda^p V^*)$ 
defined by 
\[
T_A^{[p]}=(\tr A)A^{[p]}-A^{[p]}\circ A^{[p]},
\]
where $A^{[p]}\in\mathrm{Sym}(\Lambda^p V^*)$ 
is given by 
\[
(A^{[p]}\omega)(v_1,\dots,v_p)
=\sum_{i=1}^p
\omega(v_1,\dots,Av_i,\dots,v_p)
\]
for $\omega\in\Lambda^p V^*$ and 
$v_1,\dots,v_p\in V$. 

Choose an orthonormal basis $\{e_i\}_{i=1}^n$ 
of $V$ consisting of eigenvectors of $A$, 
with $Ae_i=k_i e_i$, and let $\{\omega_i\}_{i=1}^n$ 
be its dual basis. Then the $p$-forms 
\[
\omega_a=\omega_{i_1}\wedge\cdots\wedge\omega_{i_p},
\qquad a=(i_1,\dots,i_p)\in I_p,
\]
constitute an orthonormal basis of $\Lambda^p V^*$ 
consisting of eigenvectors of $A^{[p]}$, and hence 
of $T_A^{[p]}$. 
As observed in Lemma~2 of \cite{Savo}, the eigenvalues 
of $T_A^{[p]}$ are given by 
\begin{equation}\label{lambda}
\lambda_a(T_A^{[p]})=K_aK_{\star a},
\qquad a\in I_p,
\end{equation}
where $\star a=(i_{p+1},\dots,i_n)\in I_{n-p}$ 
is the complementary multi-index determined by 
\[
\{i_{p+1},\dots,i_n\}
=\{1,\dots,n\}\smallsetminus\{i_1,\dots,i_p\}.
\]
In particular, the lowest eigenvalue of $T_A^{[p]}$ 
is given by 
\[
\min_{a\in I_p}\lambda_a(T_A^{[p]})
=\min_{\substack{\omega\in\Lambda^p V^*\\
\|\omega\|=1}}
\langle T_A^{[p]}\omega,\omega\rangle.
\]

For each $A\in\mathrm{Sym}(V)$, we denote by 
\[
\mathring A=A-H_A\mathrm{Id}_V
\]
its traceless part, where $H_A=(\tr A)/n$ 
and $\mathrm{Id}_V$ is the identity endomorphism 
of $V$. Throughout, $\|A\|$ denotes the 
Hilbert--Schmidt norm of $A$. 

The inequality in the following lemma was 
essentially established in \cite[Lemma~14]{Savo} 
(see also \cite[Lemma~12]{OV}). 
Here, we additionally characterize the lowest 
eigenspace of $T_A^{[p]}$ in the equality case. 

\begin{lemma}\label{lem1}
For every $A\in\mathrm{Sym}(V)$ with $\tr A\geq0$ 
and each integer $1\leq p\leq n/2$, the following 
assertions hold: 
\begin{enumerate}[
label=(\roman*),
topsep=1pt,
itemsep=0.5ex,
leftmargin=*,
partopsep=0.2ex,
parsep=0.2ex
]

\item
The lowest eigenvalue of $T_A^{[p]}$ satisfies 
\begin{equation}\label{basineq1}
\min_{a\in I_p}\lambda_a(T_A^{[p]})
\geq\frac14(\tr A)^2
-\frac14\Big(
\frac{n-2p}{n}\tr A
+\sqrt{\frac{4p(n-p)}{n}}\,\|\mathring A\|
\Big)^2.
\end{equation}

\item
Suppose that equality holds in \eqref{basineq1}. 
Then: 
\begin{enumerate}[
label=(\alph*),
topsep=1pt,
itemsep=0.5ex,
leftmargin=*,
partopsep=0.2ex,
parsep=0.2ex
]

\item
Either $A$ is a scalar multiple of the identity 
or it has exactly two distinct eigenvalues 
$\lambda$ and $\mu$ of multiplicities $p$ 
and $n-p$, respectively. In the latter case, 
if $\tr A>0$ and $p<n/2$, then $\lambda<\mu$. 

\item
If $A$ is not a scalar multiple of the identity, 
then the lowest eigenvalue of $T_A^{[p]}$ is 
$p(n-p)\lambda\mu$, and the corresponding 
eigenspace is given by 
\[
\begin{cases}
\spa\left\{
\omega_1\wedge\cdots\wedge\omega_p,\,
\omega_{p+1}\wedge\cdots\wedge\omega_n
\right\}
&\text{if }p=n/2,\\[1mm]
\spa\left\{
\omega_1\wedge\cdots\wedge\omega_p
\right\}
&\text{if }p<n/2,
\end{cases}
\]
where $\{\omega_i\}_{i=1}^n$ is the dual basis 
of any orthonormal basis $\{e_i\}_{i=1}^n$ 
of $V$ such that 
\[
V_\lambda=\spa\{e_1,\ldots,e_p\},
\qquad
V_\mu=\spa\{e_{p+1},\ldots,e_n\},
\]
with $V_\lambda$ and $V_\mu$ denoting the 
eigenspaces of $A$ corresponding to $\lambda$ 
and $\mu$, respectively. 
\end{enumerate}
\end{enumerate}
\end{lemma}

\begin{proof}
Let $k_1,\dots,k_n$ be the 
eigenvalues of $A$. Then the eigenvalues of 
$\mathring A$ are 
\[
\mathring k_i=k_i-\frac{1}{n}\tr A,
\qquad 1\leq i\leq n.
\]
For each $a\in I_p$, set 
\[
\mathring K_a=\sum_{i\in a}\mathring k_i.
\]
Since $\tr\mathring A=0$, we have 
$\mathring K_{\star a}=-\mathring K_a$. 
By the Cauchy--Schwarz inequality, we obtain 
\begin{align*}
\mathring K_a^2
\leq p\sum_{i\in a}\mathring k_i^2,\qquad
\mathring K_a^2
\leq(n-p)\sum_{i\in\star a}\mathring k_i^2.
\end{align*}
Dividing these inequalities by $p$ and $n-p$, 
respectively, and adding them, we obtain 
\begin{equation}\label{ineq1}
|\mathring K_a|
\leq\sqrt{\frac{p(n-p)}{n}}\,\|\mathring A\|.
\end{equation}
Moreover, equality holds in \eqref{ineq1} if and 
only if 
\begin{equation}\label{equality-alg}
\mathring k_{i_1}=\cdots=\mathring k_{i_p}
\quad\text{and}\quad
\mathring k_{i_{p+1}}=\cdots=\mathring k_{i_n},
\end{equation}
where $a=(i_1,\dots,i_p)$ and 
$\star a=(i_{p+1},\dots,i_n)$. 

On the other hand, we have 
\[
K_a=\frac pn \tr A+\mathring K_a
\quad\text{and}\quad
K_{\star a}=\frac{n-p}{n}\tr A-\mathring K_a.
\]
Since $\tr A\geq0$ and $2p\leq n$, it follows from 
\eqref{ineq1} that 
\begin{align}
|K_{\star a}-K_a|
&=\Big|\frac{n-2p}{n}\tr A-2\mathring K_a\Big|
\leq\frac{n-2p}{n}\tr A+2|\mathring K_a|
\nonumber\\
&\leq\frac{n-2p}{n}\tr A
+\sqrt{\frac{4p(n-p)}{n}}\,\|\mathring A\|.
\label{ineq-alg-diff}
\end{align}
Combining \eqref{lambda} with \eqref{ineq-alg-diff}, 
we obtain 
\begin{align*}
\lambda_a(T_A^{[p]})
&=K_aK_{\star a}=\frac14(\tr A)^2-\frac14(K_{\star a}-K_a)^2\\
&\geq\frac14(\tr A)^2-\frac14\Big(
\frac{n-2p}{n}\tr A
+\sqrt{\frac{4p(n-p)}{n}}\,\|\mathring A\|
\Big)^2.
\end{align*}
This proves part $(i)$. 

Suppose now that equality holds in \eqref{basineq1}, 
and choose $a\in I_p$ such that 
$\lambda_a(T_A^{[p]})$ is the lowest eigenvalue 
of $T_A^{[p]}$. Then equality holds throughout 
\eqref{ineq-alg-diff}, and hence in \eqref{ineq1}. 
Therefore, by \eqref{equality-alg}, after relabeling 
the eigenvalues of $A$, we have 
\[
\lambda=k_1=\cdots=k_p
\quad\text{and}\quad
\mu=k_{p+1}=\cdots=k_n.
\]
If $\lambda=\mu$, then $A$ is a scalar multiple 
of the identity. 

Assume henceforth that $\lambda\neq\mu$. 
If $\tr A>0$ and $p<n/2$, equality in the first 
inequality in \eqref{ineq-alg-diff} implies that 
\[
\mathring K_a=p\Big(\lambda-\frac 1n\tr A\Big)\leq0. 
\]
Since $\lambda\neq\mu$, we have 
$\mathring K_a\neq0$, and thus 
\[
\lambda<\frac1n\tr A
=\frac{p\lambda+(n-p)\mu}{n}.
\]
Consequently, $\lambda<\mu$, which completes 
the proof of part $(ii)(a)$. 

By \eqref{lambda}, the lowest eigenvalue of 
$T_A^{[p]}$ is 
\[
\min_{a\in I_p}\lambda_a(T_A^{[p]})
=p(n-p)\lambda\mu.
\]
Let $b\in I_p$ be any multi-index for which 
$\lambda_b(T_A^{[p]})$ is the lowest eigenvalue 
of $T_A^{[p]}$. Applying the preceding equality 
argument to $b$, we conclude that the eigenvalues 
of $A$ indexed by $b$ are all equal, and so are 
those indexed by $\star b$. 

Since $\lambda\neq\mu$, this is possible only if 
$b=(1,\dots,p)$ or if $n=2p$ and 
$b=(p+1,\dots,2p)$. Conversely, each of these 
multi-indices gives rise to the eigenvalue 
$p(n-p)\lambda\mu$ of $T_A^{[p]}$. 
The description of the corresponding eigenspace 
now follows from the fact that the forms 
\[
\omega_b=\omega_{i_1}\wedge\cdots\wedge\omega_{i_p},
\qquad b=(i_1,\dots,i_p)\in I_p,
\]
constitute an orthonormal basis of $\Lambda^p V^*$ 
consisting of eigenvectors of $T_A^{[p]}$. 
This proves part $(ii)(b)$ and completes the proof. 
\end{proof}

\subsection{An algebraic inequality for symmetric
bilinear forms}
Let $W$ be an $m$-dimensional real vector space 
equipped with a positive definite inner product 
which, by abuse of notation, is again denoted by 
$\langle\cdot,\cdot\rangle$. We denote by 
$\Hom(V\times V,W)$ the space of all 
$W$-valued bilinear maps and by 
$\mathrm{Sym}(V\times V,W)$ the subspace 
that consists of all symmetric bilinear forms. 
The space $\mathrm{Sym}(V\times V,W)$ is 
equipped with the natural Euclidean norm 
given by 
\[
\|\beta\|^2
=\sum_{i,j=1}^n\|\beta(e_i,e_j)\|^2,
\]
where $\{e_i\}_{i=1}^n$ is an arbitrary 
orthonormal basis of $V$. For each 
$\beta\in\mathrm{Sym}(V\times V,W)$, 
we associate the linear map 
\[
\beta^\sharp\colon W\to\mathrm{Sym}(V),
\qquad \xi\mapsto\beta^\sharp(\xi),
\]
defined by 
\[
\langle\beta^\sharp(\xi)v_1,v_2\rangle
=\langle\beta(v_1,v_2),\xi\rangle
\]
for all $v_1,v_2\in V$ and $\xi\in W$. 

For each integer $1\leq p\leq n-1$, we 
define the map 
\[
\mathsf B^{[p]}\colon
\mathrm{Sym}(V\times V,W)
\to\mathrm{Sym}(\Lambda^p V^*)
\]
by
\[
\mathsf B^{[p]}(\beta)
=\sum_{\a=1}^m
T_{\beta^\sharp(\xi_\a)}^{[p]},
\]
where $\{\xi_\a\}_{\a=1}^m$ 
is an arbitrary orthonormal basis of $W$. 
Observe that $\mathsf B^{[p]}(\beta)$ 
is independent of the choice of this basis.
We denote its lowest eigenvalue by 
$\varrho_p(\beta)$.

For convenience, we set 
$\mathsf H_\beta= \left(1/n\right) \tr\beta$ 
and denote by 
$\mathring{\beta}= \beta-\<\cdot, \cdot \>\mathsf H_\beta$ 
the traceless part of each 
$\beta\in \mathrm{Sym}(V\times V,W)$. 
The image of $\beta$ is the subspace 
$\mathrm{Im}\, \beta \subseteq W$ given by
$$
\mathrm{Im}\, \beta=\spa\left\{\beta (v_1,v_2): v_1,v_2\in V\right\}. 
$$ 

The following will be an important tool in our proofs. 

\begin{proposition}\label{propalgebraic}
For every $\beta\in\mathrm{Sym}(V\times V,W)$ 
and each integer $1\leq p\leq n/2$, the lowest 
eigenvalue of $\mathsf B^{[p]}(\beta)$ satisfies 
\begin{equation}\label{ineq2}
\varrho_p(\beta)
\geq\frac{p(n-p)}{n}
\Big(
n\|\mathsf H_\beta\|^2
-\frac{n(n-2p)}{\sqrt{np(n-p)}}
\|\mathsf H_\beta\|\|\mathring\beta\|
-\|\mathring\beta\|^2
\Big).
\end{equation}

Suppose now that equality holds in \eqref{ineq2} 
and that $(n,p)\neq(4,2)$. Then either 
$\mathring\beta=0$, or there exist two distinct 
vectors $\eta_1,\eta_2\in W$ and an orthogonal 
decomposition $V=V_1\oplus V_2$ with 
$\dim V_1=p$ and $\dim V_2=n-p$ such that 
\begin{equation}\label{beta-splitting}
\beta(v,w)=\langle v,w\rangle\eta_i
\quad\text{for all }v\in V,\ w\in V_i,
\quad i=1,2.
\end{equation}
In the latter case, the lowest eigenvalue of 
$\mathsf B^{[p]}(\beta)$ is 
\[
\varrho_p(\beta)=p(n-p)\langle\eta_1,\eta_2\rangle,
\]
and the corresponding eigenspace is given by 
\[
\begin{cases}
\spa\left\{
\omega_1\wedge\cdots\wedge\omega_p,\,
\omega_{p+1}\wedge\cdots\wedge\omega_n
\right\}
&\text{if }p=n/2,\\[1mm]
\spa\left\{
\omega_1\wedge\cdots\wedge\omega_p
\right\}
&\text{if }p<n/2,
\end{cases}
\]
where $\{\omega_i\}_{i=1}^n$ is the dual basis 
of any orthonormal basis $\{e_i\}_{i=1}^n$ 
adapted to the decomposition $V=V_1\oplus V_2$. 

If, in addition, $\mathsf H_\beta\neq0$ and $p<n/2$, 
then $\mathrm{Im}\,\beta=\spa\{\mathsf H_\beta\}$. 
\end{proposition}

The proof of Proposition~\ref{propalgebraic} 
requires the following algebraic preliminaries. 

\subsection{Exterior forms and uniqueness of 
orthogonal decompositions}
Let $V$ be an $n$-dimensional Euclidean vector 
space. For $X\in V$ and $p\geq1$, the interior 
multiplication by $X$ is the linear map 
\[
\iota_X\colon\Lambda^p V^*\longrightarrow\Lambda^{p-1}V^*,
\qquad
(\iota_X\o)(X_1,\ldots,X_{p-1})
=\o(X,X_1,\ldots,X_{p-1}).
\]
Here, as usual, $\Lambda^0 V^*=\mathbb R$. In particular, for 
covectors $\a_1,\dots,\a_p\in V^*$, 
\begin{equation}\label{eq:contraction}
\iota_X(\a_1\wedge\cdots\wedge\a_p)
=\sum_{j=1}^p(-1)^{j-1}\a_j(X)
\,\a_1\wedge\cdots\wedge\widehat{\a_j}\wedge\cdots\wedge\a_p,
\end{equation}
where the hat indicates that $\a_j$ is omitted. 
For a decomposable multivector 
$X_1\wedge\cdots\wedge X_r$, we define 
\[
\iota_{X_1\wedge\cdots\wedge X_r}\o
=\iota_{X_r}\circ\cdots\circ\iota_{X_1}\o,
\]
and extend this definition linearly to $\Lambda^r V$. 

A nonzero form $\o\in\Lambda^p V^*$ is called 
decomposable if there exist linearly independent 
covectors $\theta_1,\dots,\theta_p\in V^*$ such that 
$\o=\theta_1\wedge\dots\wedge\theta_p$. 

For a form $\o$ of positive degree, define 
\[
\ker_V\o=\{X\in V:\iota_X\o=0\}.
\]
If $\o=\a_1\wedge\cdots\wedge\a_k$ is nonzero 
and decomposable, then the $(k-1)$-forms obtained 
by omitting one covector from the wedge product 
are linearly independent. Thus, \eqref{eq:contraction} 
gives 
\begin{equation}\label{eq:kernel}
\ker_V\o=\bigcap_{j=1}^k\ker\a_j,
\qquad \dim\ker_V\o=n-k.
\end{equation}
Hence, every 
nonzero decomposable $p$-form 
$\o=\theta_1\wedge\cdots\wedge\theta_p$ uniquely 
determines a $p$-dimensional subspace of $V$, namely 
\be\label{ker}
(\ker_V\o)^\perp=\spa\{\theta_1^\sharp,\ldots,\theta_p^\sharp\}, 
\ee
where $\theta_j^\sharp$ denotes the metric dual of $\theta_j$.

We will use the following criterion for decomposability. 
\begin{lemma}\label{dec}
Let $2\le p\le n$ and $0\neq\o\in\Lambda^p V^*$. 
The following assertions hold:
\begin{enumerate}[
label=(\roman*),
topsep=1pt,
itemsep=0.5ex,
leftmargin=*,
partopsep=0.2ex,
parsep=0.2ex
]

\item
The form $\o$ is decomposable if and only if 
$\iota_\xi\o\wedge\o=0$ for all $\xi\in\Lambda^{p-1}V$. 

\item If $p\geq3$ and $\o$ is decomposable, 
then $\iota_X\o$ is either decomposable or 
zero for every $X\in V$. 
\end{enumerate}
\end{lemma}
\proof
Part $(i)$ was proved in \cite[Theorem 1]{em}. 
Now suppose that $\o=\theta_1\wedge\cdots\wedge\theta_p$ 
is nonzero and decomposable. Then the covectors 
$\theta_j$ are linearly independent. 
We extend $\{\theta_j\}_{j=1}^p$ to a basis 
$\{\theta_\ell\}_{\ell=1}^n$ of $V^*$. 
Let $\{e_\ell\}_{\ell=1}^n$ denote the dual 
basis in $V$. 
For any $X_1,\ldots,X_{p-2}\in V$, we have 
$$
\iota_{X_1\wedge\cdots\wedge X_{p-2}}\circ\iota_X\o
=\sum_{\ell=1}^n\o(X,X_1,\dots, X_{p-2}, e_\ell)\theta_\ell.
$$
Using \eqref{eq:contraction}, we obtain 
$$
\left(\iota_{X_1\wedge\cdots\wedge X_{p-2}}\circ\iota_X\o\right)\wedge\iota_X\o
=\sum_{i=1}^p\theta_i(X)\o\left(X,X_1,\dots, X_{p-2}, e_i\right)\theta_1\wedge\cdots\wedge\theta_p.
$$
Since $\o=\theta_1\wedge\cdots\wedge\theta_p$, we have 
\begin{align*}
\sum_{i=1}^p\theta_i(X)\o\left(X,X_1,\dots, X_{p-2}, e_i\right)
&=\theta_1\wedge\cdots\wedge\theta_p\big(X,X_1,\dots, X_{p-2}, Y\big)\\
&=\theta_1\wedge\cdots\wedge\theta_p\big(Y+Z,X_1,\dots, X_{p-2}, Y \big)=0,
\end{align*}
where 
$$
Y=\sum_{i=1}^p\theta_i(X)e_i,\qquad 
Z=\sum_{k=p+1}^{n}\theta_k(X)e_k.
$$
Hence, if $\iota_X\o$ is nonzero, part $(i)$ 
implies that it is decomposable. 
\qed

\begin{lemma}\label{iX}
Suppose that $V=E\oplus F$ is an orthogonal 
decomposition with $\dim E=\dim F=p\geq3$. 
Let $\{e_i\}_{i=1}^{2p}$ be an orthonormal basis 
of $V$ adapted to this decomposition, with dual 
basis $\{\o_i\}_{i=1}^{2p}$, and suppose that 
$\o\in\Lambda^p V^*$ is given by 
\[
\o=a\varphi+b\eta,\qquad
\varphi=\o_1\wedge\cdots\wedge\o_p,\qquad
\eta=\o_{p+1}\wedge\cdots\wedge\o_{2p},
\]
where $ab\neq0$. Then $E\cup F$ is precisely 
the set of all $X\in V$ for which $\iota_X\o$ 
is decomposable or zero. 
\end{lemma}
\proof
If $X\in E\cup F$, then either 
$\iota_X\o=a\iota_X\varphi$ or 
$\iota_X\o=b\iota_X\eta$. Thus, part $(ii)$ 
of Lemma \ref{dec} implies that $\iota_X\o$ 
is decomposable or zero. 

Conversely, suppose that $\iota_X\o$ is 
decomposable or zero for some $X\in V$. 
Then part $(i)$ of Lemma \ref{dec} implies 
\be\label{...}
\left(\iota_{X_1\wedge\cdots\wedge X_{p-2}}
\circ\iota_X\o\right)\wedge\iota_X\o
=0
\ee
for every multivector $X_1\wedge\cdots\wedge X_{p-2}$.
Clearly,
$$
\iota_{X_1\wedge\cdots\wedge X_{p-2}}\circ\iota_X\o
=\sum_{j=1}^p\o\left(X,X_1,\dots,X_{p-2},e_j\right)\o_j
+\sum_{k=p+1}^n\o\left(X,X_1,\dots,X_{p-2},e_k\right)\o_k
$$
for every $X_1,\dots,X_{p-2}\in V$. Now choose 
$X_1,\ldots,X_{p-2}\in E$ and write $X=X_E+X_F$ 
with respect to the orthogonal decomposition 
$V=E\oplus F$. It follows that 
$$
\iota_{X_1\wedge\cdots\wedge X_{p-2}}\circ\iota_X\o
=a\sum_{j=1}^p\varphi\left(X_E,X_1,\dots,X_{p-2},e_j\right)\o_j.
$$
On the other hand, 
\begin{align*}
\iota_X\o
&=a\iota_{X_E}\varphi+b\iota_{X_F}\eta\\
&=a\sum_{j=1}^p(-1)^{j-1}\o_j(X_E)
\o_1\wedge\cdots\wedge\widehat{\o_j}
\wedge\cdots\wedge\o_p\\
&\quad+b\sum_{k=p+1}^n(-1)^{k-p-1}\o_k(X_F)
\o_{p+1}\wedge\cdots\wedge\widehat{\o_k}
\wedge\cdots\wedge\o_n.
\end{align*} 

Hence,
\begin{align*}
&\left(\iota_{X_1\wedge\cdots\wedge X_{p-2}}
\circ\iota_X\o\right)\wedge\iota_X\o\\
&=a^2\sum_{j=1}^p\o_j(X_E)
\varphi(X_E,X_1,\dots,X_{p-2},e_j)
\o_1\wedge\cdots\wedge\o_p\\
&\quad+ab\sum_{i=1}^p\sum_{k=p+1}^n
(-1)^{k-p-1}\o_k(X_F)
\varphi(X_E,X_1,\dots,X_{p-2},e_i)\\
&\hspace{3em}\cdot
\o_i\wedge\o_{p+1}\wedge\cdots
\wedge\widehat{\o_k}\wedge\cdots\wedge\o_n.
\end{align*}
The first term on the right-hand side vanishes,
since
\[
\sum_{j=1}^p\o_j(X_E)
\varphi(X_E,X_1,\dots,X_{p-2},e_j)
=\varphi(X_E,X_1,\dots,X_{p-2},X_E)=0.
\]
Combining the above with \eqref{...} and using
the linear independence of the corresponding
$p$-forms, we obtain
\be\label{ki}
\o_k(X_F)\varphi(X_E,X_1,\dots,X_{p-2},e_i)=0,
\qquad 1\leq i\leq p,\quad p+1\leq k\leq n,
\ee
for every $X_1,\dots,X_{p-2}\in E$.

We claim that $X\in E\cup F$. Suppose that 
$X\notin E$. Then $\o_k(X_F)\neq0$ for some 
$p+1\leq k\leq n$. Thus, \eqref{ki} implies that 
$$
\varphi(X_E,X_1,\dots,X_{p-2},e_i)=0, \qquad 1\le i\le p,
$$
for every $X_1,\dots, X_{p-2}\in E$. Consequently,
$$
\varphi(X_E,e_1,\dots,\widehat e_i,\dots,e_p)=0, \qquad 1\le i\le p,
$$
which shows that $\o_i(X_E)=0$ for all $1\le i\le p$. Hence, 
$X\in F$, and this completes the proof.
\qed

\begin{lemma}\label{forms}
Let $\{e_i\}_{i=1}^{n}$ and $\{\tilde e_i\}_{i=1}^{n}$ be 
two orthonormal bases of $V$ with corresponding dual bases 
$\{\omega_i\}_{i=1}^{n}$ and $\{\tilde\omega_i\}_{i=1}^{n}$. 
Suppose that, for some integer $1\leq p\leq n-1$, there exist 
nonzero real numbers $a$ and $\tilde a$ such that 
\begin{equation}\label{eq:forms}
a\,\omega_1\wedge\cdots\wedge\omega_p
=\tilde a\,\tilde\omega_1\wedge\cdots\wedge\tilde\omega_p.
\end{equation}
Then $
\spa\{e_i\}_{i=1}^{p}=\spa\{\tilde e_i\}_{i=1}^{p}$. 
\end{lemma}

\begin{proof} 
Let $\eta$ denote the common nonzero $p$-form 
in \eqref{eq:forms}. By \eqref{ker}, we obtain 
\[
\spa\{e_i\}_{i=1}^p
=(\ker_V\eta)^\perp
=\spa\{\tilde e_i\}_{i=1}^p,
\]
as desired. 
\end{proof}

\begin{lemma}\label{lem:decomposition}
Suppose that $n=2p$, $p\geq3$, and let 
$\{e_i\}_{i=1}^{2p}$ and $\{\tilde e_i\}_{i=1}^{2p}$ 
be two orthonormal bases of $V$ with dual bases 
$\{\omega_i\}_{i=1}^{2p}$ and 
$\{\tilde\omega_i\}_{i=1}^{2p}$, respectively. 
If
\begin{align*}
&a\,\omega_1\wedge\cdots\wedge\omega_p
+b\,\omega_{p+1}\wedge\cdots\wedge\omega_{2p}
=\tilde a\,\tilde\omega_1\wedge\cdots
\wedge\tilde\omega_p
+\tilde b\,\tilde\omega_{p+1}\wedge\cdots
\wedge\tilde\omega_{2p}
\end{align*}
for pairs $(a,b),(\tilde a,\tilde b)\in\R^2\smallsetminus\{(0,0)\}$, then 
\[
\left\{
\spa\{e_i\}_{i=1}^{p},
\spa\{e_i\}_{i=p+1}^{2p}
\right\}
=
\left\{
\spa\{\tilde e_i\}_{i=1}^{p},
\spa\{\tilde e_i\}_{i=p+1}^{2p}
\right\}.
\]
\end{lemma}

\begin{proof}
Set 
\begin{align*}
E=\spa\{e_i\}_{i=1}^{p}, \quad
F=\spa\{e_i\}_{i=p+1}^{2p},
\quad\widetilde E=\spa\{\tilde e_i\}_{i=1}^{p},
\quad\widetilde F=\spa\{\tilde e_i\}_{i=p+1}^{2p}.
\end{align*}
Let 
\[
\varphi=\omega_1\wedge\cdots\wedge\omega_p,
\qquad
\eta=\omega_{p+1}\wedge\cdots\wedge\omega_{2p},
\]
and define $\tilde\varphi$ and $\tilde\eta$ 
analogously. 
By assumption, the nonzero $p$-form 
\[
\o=a\varphi+b\eta=\tilde a\tilde\varphi+\tilde b\tilde\eta
\]
admits two such representations. 

We distinguish two cases. 
\vspace{0.5ex}

\noindent\textit{Case 1: $ab=0$.}
Without loss of generality, assume that $a\neq0$ and 
$b=0$. Then $\o=a\varphi$ and part $(ii)$ of Lemma 
\ref{dec} implies that $\iota_X\o$ is 
decomposable or zero for every $X\in V$. 

We claim that $\tilde a\tilde b=0$. Suppose, to the contrary, 
that $\tilde a\tilde b\neq0$. Then Lemma \ref{iX} would 
imply that $\widetilde E\cup \widetilde F=V$, which is a contradiction. 
Therefore $\tilde a\tilde b=0$. It follows from Lemma 
\ref{forms} that either 
$F=\ker_V\varphi=\widetilde F$ or 
$F=\ker_V\varphi=\widetilde E$. Taking 
orthogonal complements yields the desired conclusion. 
\vspace{0.5ex}

\noindent\textit{Case 2: $ab\neq0$.}
By the preceding argument, with the two 
representations interchanged, we also have 
$\tilde a\tilde b\neq0$. Then Lemma \ref{iX} implies 
that $E\cup F=\widetilde E\cup\widetilde F$. 
We claim that $E\subseteq\widetilde E$ or 
$E\subseteq\widetilde F$. Suppose to the 
contrary that there exist vectors 
$u\in E\smallsetminus\widetilde E$ and 
$v\in E\smallsetminus\widetilde F$. Clearly, 
$u\in\widetilde F$, $v\in\widetilde E$, and 
$u+v\in E\subseteq\widetilde E\cup\widetilde F$. 
Hence, $u+v\in\widetilde E$ or 
$u+v\in\widetilde F$, contradicting the fact 
that $u$ and $v$ are nonzero and 
$\widetilde E\cap\widetilde F=\{0\}$. 

Therefore either $E\subseteq\widetilde E$ or 
$E\subseteq\widetilde F$. By dimensional 
considerations and orthogonality, 
we obtain $\{E,F\}=\{\widetilde E,\widetilde F\}$. 
This completes the proof. 
\end{proof}

\begin{remark}
\emph{
The restriction $p\geq3$ is essential. When 
$p=2$, the spaces $\Lambda^{p-2}E^*$ 
and $\Lambda^{p-2}F^*$ both coincide 
with $\mathbb R$, rather than being 
orthogonal. Here and above the dual 
spaces are embedded into $V^*$ via 
the orthogonal decomposition.}
\emph{
For an explicit counterexample in 
dimension four, take 
\begin{align*}
\tilde e_1=\frac{1}{\sqrt{2}}(e_1+e_3), \;\;\;\tilde e_2=\frac{1}{\sqrt{2}}(e_2+e_4),
\;\;\;\tilde e_3=\frac{1}{\sqrt{2}}(e_1-e_3), \;\;\;\tilde e_4=\frac{1}{\sqrt{2}}(e_2-e_4).
\end{align*}
Then the corresponding dual bases satisfy 
\[
\tilde\omega_1\wedge\tilde\omega_2+\tilde\omega_3\wedge\tilde\omega_4
=\omega_1\wedge\omega_2+\omega_3\wedge\omega_4,
\]
although the unordered pairs of subspaces 
appearing in the conclusion of 
Lemma~\ref{lem:decomposition} are distinct. 
For $p=1$, the analogous assertion also 
fails, since every orthogonal decomposition 
into lines spans the entire space of one-forms. 
}
\end{remark}

\flushbottom

\subsection{Proof of Proposition~\ref{propalgebraic}}

\begin{proof}[Proof of Proposition~\ref{propalgebraic}] 
Choose an orthonormal basis 
$\{\xi_\a\}_{\a=1}^m$ of $W$ such that 
$\mathsf H_\beta=\|\mathsf H_\beta\|\xi_1$ 
if $\mathsf H_\beta\neq0$, and choose an 
arbitrary orthonormal basis otherwise. 
For convenience, set 
$A_\a=\beta^\sharp(\xi_\a)$, 
$1\leq\a\leq m$. Then 
\[
\tr A_1=n\|\mathsf H_\beta\|,
\qquad
\tr A_\a=0,\quad 2\leq\a\leq m,
\]
and 
\[
\mathring A_\a
=\mathring\beta^\sharp(\xi_\a),
\qquad
\|\mathring\beta\|^2
=\sum_{\a=1}^m\|\mathring A_\a\|^2.
\]

By Lemma~\ref{lem1}, the lowest eigenvalues of 
$T_{A_\a}^{[p]}$ satisfy 
\begin{align}
\lambda_{\min}(T_{A_1}^{[p]})
&\geq\frac{n^2}{4}\|\mathsf H_\beta\|^2
-\frac14\Big(
(n-2p)\|\mathsf H_\beta\|
+\sqrt{\frac{4p(n-p)}{n}}\,
\|\mathring A_1\|
\Big)^2
\label{ineq5}
\end{align}
and 
\begin{equation}\label{ineq6}
\lambda_{\min}(T_{A_\a}^{[p]})
\geq-\frac{p(n-p)}{n}\|\mathring A_\a\|^2,
\qquad 2\leq\a\leq m.
\end{equation}
Since 
\[
\mathsf B^{[p]}(\beta)
=\sum_{\a=1}^m T_{A_\a}^{[p]},
\]
the variational characterization of the lowest 
eigenvalue yields 
\[
\varrho_p(\beta)
\geq\sum_{\a=1}^m
\lambda_{\min}(T_{A_\a}^{[p]}).
\]
Combining this with \eqref{ineq5} and 
\eqref{ineq6}, we obtain 
\begin{align}
\varrho_p(\beta)
&\geq p(n-p)\|\mathsf H_\beta\|^2
-\frac{p(n-p)}{n}\|\mathring\beta\|^2
-(n-2p)\sqrt{\frac{p(n-p)}{n}}\,
\|\mathsf H_\beta\|\|\mathring A_1\|
\nonumber\\
&\geq p(n-p)\|\mathsf H_\beta\|^2
-\frac{p(n-p)}{n}\|\mathring\beta\|^2
-(n-2p)\sqrt{\frac{p(n-p)}{n}}\,
\|\mathsf H_\beta\|\|\mathring\beta\|,
\label{ineq-beta}
\end{align}
where the last inequality follows from 
$\|\mathring A_1\|\leq\|\mathring\beta\|$. 
This proves \eqref{ineq2}. 

Suppose now that equality holds in \eqref{ineq2}. 
Let $\omega\in\Lambda^p V^*$ be a unit eigenvector 
of $\mathsf B^{[p]}(\beta)$ corresponding to 
$\varrho_p(\beta)$. Then 
\begin{align*}
\varrho_p(\beta)
&=\langle\mathsf B^{[p]}(\beta)\omega,\omega\rangle
=\sum_{\a=1}^m
\langle T_{A_\a}^{[p]}\omega,\omega\rangle
\geq\sum_{\a=1}^m
\lambda_{\min}(T_{A_\a}^{[p]}).
\end{align*}
Since equality holds in \eqref{ineq2}, all the 
inequalities leading to \eqref{ineq-beta} 
hold as equalities. In particular, 
\[
\langle T_{A_\a}^{[p]}\omega,\omega\rangle
=\lambda_{\min}(T_{A_\a}^{[p]}),
\qquad 1\leq\a\leq m.
\]
Thus $\omega$ is a common eigenvector of the 
endomorphisms $T_{A_\a}^{[p]}$ corresponding 
to their lowest eigenvalues. Moreover, equality 
holds in \eqref{ineq5} and \eqref{ineq6}, and hence 
part $(ii)$ of Lemma~\ref{lem1} applies to each 
$A_\a$. 

Assume that $\mathring\beta\neq0$ and 
$(n,p)\neq(4,2)$. Then at least one of the 
endomorphisms $A_\a$ 
is not a scalar multiple of the identity. 
By part $(ii)$ of Lemma~\ref{lem1}, each nonscalar 
endomorphism $A_\a$ has exactly two distinct 
eigenvalues $\lambda_\a$ and $\mu_\a$ 
with multiplicities $p$ and $n-p$, respectively. 
Denote the corresponding eigenspaces by 
$V_{\lambda_\a}$ and $V_{\mu_\a}$. 

For each nonscalar endomorphism $A_\a$, 
choose an orthonormal basis 
$\{e_i^\a\}_{i=1}^n$ adapted 
to the orthogonal decomposition 
$V=V_{\lambda_\a}\oplus V_{\mu_\a}$, 
and let $\{\omega_i^\a\}_{i=1}^n$ be its 
dual basis. By part $(ii)(b)$ of 
Lemma~\ref{lem1}, the lowest 
eigenspace of $T_{A_\a}^{[p]}$ is 
given by 
\[
\begin{cases}
\spa\left\{
\omega_1^\a\wedge\cdots\wedge\omega_p^\a,
\,
\omega_{p+1}^\a\wedge\cdots
\wedge\omega_{2p}^\a
\right\},
&\text{if }p=n/2,\\[1mm]
\spa\left\{
\omega_1^\a\wedge\cdots\wedge\omega_p^\a
\right\},
&\text{if }p<n/2.
\end{cases}
\]

Since $\omega$ belongs to the lowest eigenspace 
of every $T_{A_\a}^{[p]}$, the lowest 
eigenspaces corresponding to any two nonscalar 
endomorphisms $A_\a$ and $A_{\tilde\a}$ 
have nontrivial intersection. 

If $p=n/2$, then $p\geq3$ by our dimension 
assumptions. It follows from 
Lemma~\ref{lem:decomposition} that the unordered 
orthogonal decompositions 
$V=V_{\lambda_\a}\oplus V_{\mu_\a}$ and 
$V=V_{\lambda_{\tilde\a}}\oplus V_{\mu_{\tilde\a}}$
coincide. If $p<n/2$, the lowest eigenspaces are 
one-dimensional and hence coincide. 
By Lemma \ref{forms}, we obtain 
$
V_{\lambda_\a}=V_{\lambda_{\tilde\a}}
$ 
and 
$
V_{\mu_\a}=V_{\mu_{\tilde\a}}
$. 
Consequently, after relabeling the eigenvalues 
when necessary in the case $p=n/2$, there exists 
a common orthogonal decomposition 
\[
V=V_1\oplus V_2,
\qquad \dim V_1=p,\quad \dim V_2=n-p,
\]
such that every nonscalar endomorphism 
$A_\a$ satisfies 
\[
A_\a|_{V_1}=\lambda_\a\mathrm{Id}_{V_1},
\qquad
A_\a|_{V_2}=\mu_\a\mathrm{Id}_{V_2}.
\]
For each scalar endomorphism 
$A_\a=c_\a\mathrm{Id}_V$, set 
$\lambda_\a=\mu_\a=c_\a$. 
Thus the above identities hold for every 
$1\leq\a\leq m$. 

Setting 
\[
\eta_1=\sum_{\a=1}^m\lambda_\a\xi_\a,
\qquad
\eta_2=\sum_{\a=1}^m\mu_\a\xi_\a,
\]
we obtain 
\[
\beta(v,w)=\langle v,w\rangle\eta_i
\quad\text{for all }v\in V,\ w\in V_i,
\quad i=1,2.
\]
Moreover, $\eta_1\neq\eta_2$, since at least 
one of the endomorphisms $A_\a$ is not 
a scalar multiple of the identity. 

Furthermore, since equality holds in \eqref{ineq2}, 
the lowest eigenspace of $\mathsf B^{[p]}(\beta)$ 
is the intersection of the lowest eigenspaces 
of the endomorphisms $T_{A_\a}^{[p]}$, 
$1\leq\a\leq m$. 
By part $(ii)(b)$ of Lemma~\ref{lem1}, all the 
nonscalar endomorphisms $A_\a$ give rise to 
the same lowest eigenspace, whereas each scalar 
endomorphism $A_\a$ gives rise to a scalar 
endomorphism $T_{A_\a}^{[p]}$. 
Consequently, the lowest eigenspace of 
$\mathsf B^{[p]}(\beta)$ is as asserted. 
Moreover, by \eqref{lambda}, we obtain 
\begin{align*}
\varrho_p(\beta)
&=\sum_{\a=1}^m
p(n-p)\lambda_\a\mu_\a
=p(n-p)\langle\eta_1,\eta_2\rangle.
\end{align*}

Finally, suppose that $\mathsf H_\beta\neq0$ 
and $p<n/2$. Equality in the last inequality 
in \eqref{ineq-beta} implies that 
$\|\mathring A_1\|=\|\mathring\beta\|$. Since 
\[
\|\mathring\beta\|^2
=\sum_{\a=1}^m\|\mathring A_\a\|^2,
\]
we conclude that $\mathring A_\a=0$ 
for every $2\leq\a\leq m$. 
Taking into account that $\tr A_\a=0$ 
for $2\leq\a\leq m$, we obtain 
$A_\a=0$ for every $2\leq\a\leq m$. 
Consequently, 
\[
\mathrm{Im}\,\beta
\subseteq\spa\{\xi_1\}
=\spa\{\mathsf H_\beta\}.
\]
Since $0\neq\mathsf H_\beta\in\mathrm{Im}\,\beta$, 
the reverse inclusion also holds. 
This completes the proof. 
\end{proof}

\section{Submanifolds satisfying the pinching condition}

\subsection{The Bochner-Weitzenb\"ock operator for submanifolds}
Let $M^n$ be an oriented Riemannian manifold of 
dimension $n$. For each integer $0\leq p\leq n$, 
the Hodge Laplacian acting on differential 
$p$-forms is defined by 
$$
\Delta=d\delta+\delta d: \Omega^p(M^n)\to \Omega^p(M^n),
$$
where $d$ and $\delta$ are the differential and the 
codifferential operators, respectively. 
When $p=0$, the Hodge-Laplace 
operator is just the Laplace-Beltrami 
operator acting on $0$-forms, i.e., 
scalar functions. 

Recall that the Bochner--Weitzenb\"ock 
formula for $p$-forms is 
\[
\<\Delta\omega,\omega\>
=\frac12\Delta\|\omega\|^2
+\|\n\omega\|^2
+\<\B^{[p]}\omega,\omega\>,
\]
where 
$
\B^{[p]}\colon \Omega^p(M^n)\to \Omega^p(M^n)
$ 
is the Bochner--Weitzenb\"ock operator. 
Consequently, if $M^n$ is compact 
and $\B^{[p]}$ is positive semidefinite, 
then every harmonic $p$-form is parallel.

Let $f\colon M^n\to\bar M^{n+m}$ be an isometric 
immersion with second fundamental form $\a_f$, 
viewed as a section of the vector bundle 
$\mathrm{Hom}(TM\times TM,N_fM)$, where $N_fM$ 
denotes the normal bundle of $f$. For each normal 
vector field $\xi\in\Gamma(N_fM)$, the associated 
shape operator $A_\xi$ is defined by 
\[
\langle A_\xi X,Y\rangle
=\langle\a_f(X,Y),\xi\rangle
\]
for all $X,Y\in TM$. 

Savo \cite[Theorem~1]{Savo} proved that the 
Bochner--Weitzenb\"ock operator $\B^{[p]}$ admits 
the decomposition 
\begin{equation}\label{bosplit}
\B^{[p]}=\B^{[p]}_{\mathrm{res}}
+\B^{[p]}_{\mathrm{ext}},
\end{equation}
where $\B^{[p]}_{\mathrm{res}}$ depends only on 
the ambient curvature tensor restricted to tangent 
vectors of the submanifold and satisfies 
\begin{equation}\label{bo1}
\B^{[p]}_{\mathrm{res}}\geq p(n-p)c,
\end{equation}
provided that the curvature operator of 
$\bar M^{n+m}$ is bounded below by $c$. 
In particular, if $\bar M^{n+m}$ has constant 
sectional curvature $c$, then 
$\B^{[p]}_{\mathrm{res}}=p(n-p)c$. 

Here and throughout, scalars are identified with 
the corresponding multiples of the identity 
endomorphism, and inequalities between self-adjoint 
endomorphisms are understood in the sense of 
quadratic forms. 

The extrinsic term $\B^{[p]}_{\mathrm{ext}}$ 
is determined entirely by the second fundamental 
form of $f$ and is given by 
\[
\B^{[p]}_{\mathrm{ext}}
=\sum_{\a=1}^m T_{A_{\xi_\a}}^{[p]},
\]
where $\{\xi_\a\}_{\a=1}^m$ is any local 
orthonormal frame of the normal bundle and 
$T_{A_{\xi_\a}}^{[p]}$ is the endomorphism 
introduced in the preceding section. 
Thus, in the notation of the preceding section, 
we have 
\begin{equation}\label{boext}
\B^{[p]}_{\mathrm{ext}}(x)
=\mathsf B^{[p]}(\a_f(x))
\end{equation}
at every point $x\in M^n$. 

The following proposition provides a sharp lower 
bound for the Bochner--Weitzen-b\"ock operator in 
terms of the second fundamental form. 
Inequality \eqref{ineq4} was established by 
Savo \cite[Proposition~15]{Savo} for hypersurfaces 
and extended to arbitrary codimension in \cite{OV}. 
Here, we complement this estimate by describing 
the structure of the second fundamental form 
at points where equality holds. 
Recall that the traceless part of the second 
fundamental form is given by 
$\Phi=\a_f-\langle\cdot,\cdot\rangle\mathcal H_f$.

\begin{proposition}\label{prop}
Let $f\colon M^n\to\bar M^{n+m}$, $n\geq3$,
be an isometric immersion into a Riemannian
manifold whose curvature operator is bounded
below by a constant $c\geq0$.
Then, for each integer $1\leq p\leq n/2$
and every point $x\in M^n$, the
Bochner--Weitzenb\"ock operator of $M^n$
satisfies
\begin{equation}\label{ineq4}
\begin{split}
&\min_{\substack{\omega\in\Lambda^pT_x^*M\\
\|\omega\|=1}}
\langle\B^{[p]}\omega,\omega\rangle\geq
\frac{p(n-p)}{n}
\Big(
n(H^2+c)
-\frac{n(n-2p)}{\sqrt{np(n-p)}}H\|\Phi\|
-\|\Phi\|^2
\Big).
\end{split}
\end{equation}
Moreover, the following assertions hold:
\begin{enumerate}[
label=(\roman*),
topsep=1pt,
itemsep=0.2ex,
leftmargin=*,
partopsep=0.2ex,
parsep=0.2ex
]

\item
If the pinching condition \eqref{1} holds
at a point $x$ for $k=p$, then the
Bochner--Weitzenb\"ock operator $\B^{[p]}$
is positive semidefinite at $x$.

\item
If equality holds in \eqref{ineq4} at a point
$x$ and $(n,p)\neq(4,2)$, then either $f$ is
umbilical at $x$ or there exist two distinct
principal normals $\delta_1$ and $\delta_2$
at $x$ of multiplicities $p$ and $n-p$,
respectively, such that
\[
T_xM=E_{\delta_1}(x)\oplus E_{\delta_2}(x).
\]
In the latter case,
\[
\min_{\substack{\omega\in\Lambda^pT_x^*M\\
\|\omega\|=1}}
\langle\B^{[p]}_{\mathrm{ext}}\omega,\omega\rangle
=p(n-p)\langle\delta_1,\delta_2\rangle.
\]

If, in addition, $H(x)\neq0$ and $p<n/2$,
then
$\mathrm{Im}\,\a_f(x)
=\spa\{\mathcal H_f(x)\}$.
\end{enumerate}
\end{proposition}

\begin{proof}
Fix a point $x\in M^n$. 
Combining \eqref{bosplit}, \eqref{bo1}, and 
\eqref{boext}, we obtain 
\begin{align*}
\min_{\substack{\omega\in\Lambda^pT_x^*M\\
\|\omega\|=1}}
\langle\B^{[p]}\omega,\omega\rangle
&\geq p(n-p)c+
\min_{\substack{\omega\in\Lambda^pT_x^*M\\
\|\omega\|=1}}
\langle\B^{[p]}_{\mathrm{ext}}\omega,\omega\rangle\\
&=p(n-p)c+\varrho_p(\a_f(x)).
\end{align*}
Applying Proposition~\ref{propalgebraic} to 
$\beta=\a_f(x)$ yields \eqref{ineq4}, 
since $\mathsf H_\beta=\mathcal H_f(x)$ and 
$\mathring\beta=\Phi(x)$. 

The pinching condition \eqref{1} with $k=p$ 
is equivalent to the nonnegativity of the 
right-hand side of \eqref{ineq4} (see 
Lemma 8 in \cite{v3}). 
This proves part $(i)$.

Suppose now that equality holds in 
\eqref{ineq4} at $x$ and $(n,p)\neq(4,2)$. 
Then equality necessarily holds in 
\eqref{ineq2} of Proposition~\ref{propalgebraic} 
for $\beta=\a_f(x)$. 
Consequently, either $\Phi(x)=0$, in which 
case $f$ is umbilical at $x$, or 
there exist two distinct normal vectors 
$\delta_1,\delta_2\in N_fM(x)$ and an 
orthogonal decomposition 
\[
T_xM=V_1\oplus V_2,
\qquad \dim V_1=p,\quad \dim V_2=n-p,
\]
such that 
\[
\a_f(X,Y)=\langle X,Y\rangle\delta_i
\quad\text{for all }X\in T_xM,\ Y\in V_i,
\quad i=1,2.
\]
Since $\delta_1\neq\delta_2$, it follows that 
$V_i=E_{\delta_i}(x)$ for $i=1,2$. 
Thus $\delta_1$ and $\delta_2$ are principal 
normals of multiplicities $p$ and $n-p$, 
respectively. 
Furthermore, Proposition~\ref{propalgebraic}
yields
\[
\varrho_p(\a_f(x))
=p(n-p)\langle\delta_1,\delta_2\rangle,
\]
as asserted.

Finally, if $H(x)\neq0$ and $p<n/2$, the last 
assertion of Proposition~\ref{propalgebraic} 
gives 
$\mathrm{Im}\,\a_f(x)
=\spa\{\mathcal H_f(x)\}$. 
This completes the proof. 
\end{proof}

\subsection{The curvature operator} 

Let $(M^n,g)$ be a Riemannian manifold of 
dimension $n\geq4$ with Levi-Civit\'a connection 
$\n$ and curvature tensor $R$ given by 
$$
R(X,Y)=[\n_X,\n_Y]-\n_{[X,Y]},\qquad X,Y\in\mathcal X(M). 
$$
Recall that the \emph{curvature operator} at a point 
$x\in M^n$ is the self-adjoint endomorphism 
$$
\mathcal R_M\colon\Lambda^2T_xM\to\Lambda^2T_xM 
$$
on the second exterior power $\Lambda^2T_xM$ of 
the tangent space, defined by 
$$
\<\<\mathcal R_M(X\wedge Y),Z\wedge W\>\>
=\langle R(X,Y)W,Z\rangle,\qquad X,Y,Z,W\in T_xM, 
$$
where the inner products $\<\<\cdot,\cdot\>\>$ and 
$\<\cdot,\cdot\>$ are induced by the metric $g$. 

Let $f\colon M^n\to\bar {M}^{n+m}$, 
$n\geq4$, be an isometric immersion of a 
Riemannian manifold $(M^n,\langle\cdot,\cdot\rangle)$ 
into a Riemannian manifold 
$(\bar {M}^{n+m},\langle\cdot,\cdot\rangle)$. 
Denote by $R_M$ and $R_{\bar M}$ 
the curvature tensors of $M$ and 
$\bar {M}$, respectively. 

The \emph{restricted curvature tensor} of $f$ 
is the tensor field 
\[
R_f\colon
TM\times TM\times TM\to TM
\]
defined by 
\[
\langle R_f(X,Y)Z,W\rangle
=
\langle R_{\bar M}(f_*X,f_*Y)f_*Z,
f_*W\rangle,
\]
for all $X,Y,Z,W\in TM$. 
The Gauss equation for $f$ takes the form 
\begin{align*}
\langle R_M(X,Y)Z,W\rangle
={}&
\langle R_f(X,Y)Z,W\rangle
+\langle\a_f(X,W),\a_f(Y,Z)\rangle
-\langle\a_f(X,Z),\a_f(Y,W)\rangle,
\end{align*}
where $\a_f$ is the second fundamental 
form of $f$. 

The \emph{restricted curvature operator} of $f$ 
is the self-adjoint bundle endomorphism 
\[
{\mathcal R}_f\colon
\Lambda^2TM\to\Lambda^2TM
\]
defined by 
\[
\langle\!\langle
{\mathcal R}_f(X\wedge Y),
Z\wedge W
\rangle\!\rangle
=
\langle
R_f(X,Y)W,Z
\rangle,
\]
for all $X,Y,Z,W\in TM$. 
In terms of curvature operators, 
the Gauss equation 
takes the form 
\begin{align*}
\langle\!\langle
\mathcal R_M(X\wedge Y),Z\wedge W
\rangle\!\rangle
={}&
\langle\!\langle
{\mathcal R}_f(X\wedge Y),
Z\wedge W
\rangle\!\rangle\nonumber
+\langle\a_f(X,Z),\a_f(Y,W)\rangle
\nonumber\\
&-\langle\a_f(X,W),\a_f(Y,Z)\rangle.
\end{align*}

\begin{lemma}\label{nr}
Let $f\colon M^n\to\bar {M}^{n+m}$, 
$n\geq4$, be an isometric immersion into a 
Riemannian manifold whose curvature 
operator is bounded below by a constant 
$c\ge0$. Suppose that at every point $x\in M^n$ 
where $f$ is not umbilical, there exist two 
distinct principal normals
$\delta_1$ and $\delta_2$ of multiplicities 
$p$ and $n-p$, respectively, such that 
$$
\<\delta_1,\delta_2\>(x)=-c
\quad \text{ and }\quad 
T_xM=E_{\delta_1}(x)\oplus E_{\delta_2}(x).
$$
Then $M^n$ has nonnegative curvature operator. 
Moreover, at every nonumbilical point $x$, writing 
$E_i=E_{\delta_i}(x)$, $i=1,2$, we have 
\begin{equation}\label{n5-curv-bound}
\langle\!\langle\mathcal R_M V,V\rangle\!\rangle
\geq (c+\|\delta_1\|^2)\|V_1\|^2
+(c+\|\delta_2\|^2)\|V_2\|^2,
\end{equation}
where $V=V_1+V_{12}+V_2$ is the 
decomposition of $V\in\Lambda^2T_xM$ 
with respect to the orthogonal decomposition 
\[
\Lambda^2T_xM=\Lambda^2E_1\oplus(E_1\wedge E_2)
\oplus\Lambda^2E_2.
\]
\end{lemma}

\begin{proof}
Fix $x\in M^n$ and suppose first that $f$ 
is not umbilical at $x$. Set 
$E_i=E_{\delta_i}(x)$, $i=1,2$, and consider 
the orthogonal decomposition 
\[
\Lambda^2T_xM
=\Lambda^2E_1\oplus(E_1\wedge E_2)
\oplus\Lambda^2E_2.
\]
Write
$
V=V_1+V_{12}+V_2
$
according to this decomposition. 
By the Gauss equation and our assumptions, 
we obtain 
\begin{align*}
\langle\!\langle\mathcal R_MV,V\rangle\!\rangle
&=\langle\!\langle\mathcal R_fV,V\rangle\!\rangle
+\|\delta_1\|^2\|V_1\|^2+\langle\delta_1,\delta_2\rangle
\|V_{12}\|^2
+\|\delta_2\|^2\|V_2\|^2\\
&\geq(c+\|\delta_1\|^2)\|V_1\|^2
+(c+\|\delta_2\|^2)\|V_2\|^2\\
&\geq0.
\end{align*}
This proves \eqref{n5-curv-bound}. 

If $f$ is umbilical at $x$, then the Gauss 
equation yields 
\[
\mathcal R_M\geq(c+H^2(x))I\geq0.
\]
Therefore, $M^n$ has nonnegative curvature 
operator. 
\end{proof}

\section{Proofs of the main results} 

\subsection{Proof of Theorem~\ref{n5}}

\begin{proof}
Suppose that alternative~$(i)$ does not hold.
By Poincar\'e duality, there exists an integer
$k\leq\ell\leq n/2$ such that $b_\ell(M^n)>0$.
It follows from \cite[Lemma~8]{v3} that inequality
\eqref{1} is pointwise equivalent to
$\|\Phi\|\leq r(n,k,H,c)$, where $r(n,k,H,c)$
is the nonnegative root of the polynomial
\[
P_{n,k,H,c}(t)=t^2+\frac{n(n-2k)}{\sqrt{nk(n-k)}}Ht-n(H^2+c).
\]
Moreover, equality holds in \eqref{1} if and only if 
$\|\Phi\|=r(n,k,H,c)$. Since the function 
$s\mapsto(n-2s)/\sqrt{s(n-s)}$ is strictly decreasing on 
$(0,n/2]$, the function $r(n,s,H,c)$ is nondecreasing there. 
Consequently, 
\begin{equation}\label{doubleineq}
\|\Phi\|\leq r(n,k,H,c)\leq r(n,\ell,H,c)
\end{equation}
at every point. It follows from Proposition~\ref{prop} that 
$\B^{[\ell]}$ is positive semidefinite everywhere. 

Since $b_\ell(M^n)>0$, there exists a nonzero 
harmonic $\ell$-form $\omega$ on $M^n$. 
The Bochner--Weitzenb\"ock formula implies that 
$\omega$ is parallel and belongs to $\ker\B^{[\ell]}$ 
at every point. Since $M^n$ is connected, $\omega$ 
has constant positive norm. After normalization, we 
may assume that $\|\omega\|=1$. Thus equality 
holds in \eqref{ineq4} for $p=\ell$ and 
\begin{equation}\label{phi-ell}
n(H^2+c)-\frac{n(n-2\ell)}{\sqrt{n\ell(n-\ell)}}H\|\Phi\|
-\|\Phi\|^2=0.
\end{equation}
This forces equality throughout \eqref{doubleineq}. 
In particular, equality holds in \eqref{1} everywhere and 
\begin{equation}\label{phi-k}
n(H^2+c)-\frac{n(n-2k)}{\sqrt{nk(n-k)}}H\|\Phi\|
-\|\Phi\|^2=0.
\end{equation}
If $k<\ell$, subtracting \eqref{phi-k} from \eqref{phi-ell} 
yields $H\|\Phi\|=0$ everywhere. Since \eqref{phi-ell} implies 
that $H=0$ at every point where $\Phi=0$, we conclude that $H=0$ 
everywhere. Hence, if $k<\ell$, the immersion is minimal and 
$\|\Phi\|^2=nc$. In particular, if also $c=0$, the immersion is 
totally geodesic. 
\vspace{0.5ex}

Suppose that $f$ is totally umbilical. Then \eqref{phi-ell} implies that 
$c=H=0$. Hence $f$ is totally geodesic. The Gauss equation implies 
that $M^n$ has nonnegative curvature operator, and Theorem~5 of 
\cite{chow} yields the decomposition in alternative~$(ii)$. 
The classification of the compact irreducible factors follows from 
that theorem and the theorem of B\"ohm and Wilking \cite{bohm}, 
with the two-dimensional factors treated by the classification of 
surfaces. This proves alternative~$(ii)$. 
\vspace{0.5ex}

Hereafter, suppose that $f$ is not totally umbilical and let $M_*$ 
denote the nonempty open subset of nonumbilical points. Set 
$p=\ell$ and $q=n-p$. 

Fix $x\in M_*$. By part~$(ii)$ of Proposition~\ref{prop}, applied 
with $p=\ell$, there exist two 
distinct principal normals $\delta_1$ and $\delta_2$ 
at $x$ of multiplicities $p$ and $q$, respectively, such that 
\[
T_xM=E_{\delta_1}(x)\oplus E_{\delta_2}(x).
\]
Choose an orthonormal basis $\{e_i\}_{i=1}^n$ adapted to this 
orthogonal decomposition, and let $\{\omega_i\}_{i=1}^n$ be its 
dual basis. In particular, all shape operators are diagonal in 
this basis. We have 
\begin{equation}\label{H-Phi}
n\mathcal H_f=p\delta_1+q\delta_2,
\qquad
\|\Phi\|^2=\frac{pq}{n}\|\delta_1-\delta_2\|^2.
\end{equation}

Since $\omega$ belongs to $\ker\B^{[p]}$ and 
$\|\omega\|=1$, it follows from \eqref{ineq2}, 
\eqref{bosplit}, \eqref{bo1}, \eqref{boext}, and 
\eqref{phi-ell} that
\[
\begin{aligned}
0
&=\langle\B^{[p]}\omega,\omega\rangle
\geq pqc+
\langle\B^{[p]}_{\mathrm{ext}}\omega,\omega\rangle
\geq pqc+\varrho_p(\a_f(x))
\geq0.
\end{aligned}
\]
Consequently, equality holds throughout the 
above inequalities. In particular, equality 
holds in \eqref{ineq2} for $\beta=\a_f(x)$, 
and $\omega(x)$ belongs to the lowest eigenspace 
of $\B^{[p]}_{\mathrm{ext}}(x)$. 

Since $\Phi(x)\neq0$, Proposition 
\ref{propalgebraic} yields 
\begin{equation}\label{n5-form-shape}
\omega(x)=
\begin{cases}
a\,\omega_1\wedge\cdots\wedge\omega_p,
&\text{if }p<q,\\[1mm]
a\,\omega_1\wedge\cdots\wedge\omega_p
+b\,\omega_{p+1}\wedge\cdots\wedge\omega_n,
&\text{if }p=q,
\end{cases}
\end{equation}
where $|a|=1$ in the first case and 
$a^2+b^2=1$ in the second. 

Moreover, by Proposition \ref{propalgebraic}, 
we obtain 
\[
-pqc
=\varrho_p(\a_f(x))
=pq\langle\delta_1,\delta_2\rangle.
\]
Hence, 
\begin{equation}\label{delta12}
\langle\delta_1,\delta_2\rangle=-c
\end{equation}
at every point of $M_*$. 

Consequently, Lemma~\ref{nr} implies that 
$M^n$ has nonnegative curvature operator. 
\vspace{0.5ex}

Suppose that $b_s(M^n)>0$ for some integer $k\leq s\leq n/2$. 
Arguing as above with $s$ in place of $\ell$, we conclude that 
equality holds in \eqref{ineq4} for $p=s$ at every point. 
Fix $x\in M_*$. By part~$(ii)$ of Proposition~\ref{prop}, 
there exist two distinct principal normals $\eta_1$ and $\eta_2$ 
of multiplicities $s$ and $n-s$, respectively, such that 
\[
T_xM=E_{\eta_1}(x)\oplus E_{\eta_2}(x).
\]
As above, the same tangent space admits 
the orthogonal decomposition
$T_xM=E_{\delta_1}(x)\oplus E_{\delta_2}(x)$, 
where the multiplicities are $\ell$ and $n-\ell$. 
Distinct principal spaces are orthogonal,
and these two decompositions exhaust 
$T_xM$. Hence their unordered
pairs of principal normals coincide. 
Consequently, $\{s,n-s\}=\{\ell,n-\ell\}$. 
Since $s,\ell\leq n/2$, we obtain $s=\ell$. 
By Poincar\'e duality, 
\[
b_i(M^n)=0,\qquad
 i\in\{k,\ldots,n-k\}\smallsetminus\{\ell,n-\ell\}.
\]

Let $\mathscr H^\ell(M^n)$ denote the real vector 
space of harmonic $\ell$-forms. Since $\B^{[\ell]}$ 
is positive semidefinite, every such form is parallel 
and belongs pointwise to $\ker\B^{[\ell]}$. By connectedness, 
the evaluation map at the fixed point $x\in M_*$, 
\[
\mathscr H^\ell(M^n)\longrightarrow
\Lambda^\ell T_x^*M,\qquad \theta\longmapsto\theta(x),
\]
is injective. Applying the preceding equality 
argument to each nonzero harmonic form 
after normalization, we see that the image
of this map is contained in the lowest eigenspace 
of $\B^{[\ell]}_{\mathrm{ext}}(x)$. By 
Proposition~\ref{propalgebraic}, this eigenspace 
has dimension one if $\ell<n/2$ and two if
$\ell=n/2$. Therefore, by Hodge theory and 
$b_\ell(M^n)>0$, we conclude that $b_\ell(M^n)=1$ 
if $\ell<n/2$, whereas $b_\ell(M^n)\in\{1,2\}$ if 
$\ell=n/2$. Finally, if $\ell=n/2$ and $\ell$ is odd, 
the Hodge star preserves $\mathscr H^\ell(M^n)$ 
and satisfies $*^2=-\mathrm{Id}$ on this space. 
Thus it defines a complex structure on this real 
vector space, so $b_\ell(M^n)$ is even. The 
preceding bound then gives $b_\ell(M^n)=2$. 
\vspace{1ex}

We next claim that the universal cover $\tilde M^n$ 
of $M^n$ is isometric to a Riemannian product 
$(N_1^p,g_1)\times(N_2^q,g_2)$, 
where both factors are complete and 
simply connected. Moreover, the universal 
covering map $\pi\colon\tilde M^n\to M^n$ 
satisfies \[
\pi_*(TN_i)=E_{\delta_i},\qquad i=1,2,
\] 
at every point lying over $M_*$, after a suitable 
labeling of the principal normals. 
We distinguish two cases. 
\vspace{0.5ex}

\noindent\emph{Case I. Suppose that $p<q$.} 
By \eqref{n5-form-shape}, the parallel form $\omega$ 
is decomposable at every point of $M_*$. Since 
$M_*\neq\emptyset$, $M^n$ is connected, and parallel 
transport on exterior powers preserves decomposability, 
it follows that $\omega$ is decomposable everywhere. 

Define the distributions $\mathcal E_1$ and 
$\mathcal E_2$ on $M^n$ by 
\[
\mathcal E_2(x)=
\{X\in T_xM:\iota_X\omega=0\},
\qquad
\mathcal E_1(x)=\big(\mathcal E_2(x)\big)^\perp.
\]
Since $\omega$ is a nonzero decomposable $p$-form 
at every point, it follows from \eqref{eq:kernel} 
that $\mathcal E_1$ and $\mathcal E_2$ have constant 
ranks $p$ and $q=n-p$, respectively. 

Moreover, $\mathcal E_2$ is smooth, being the kernel 
of the smooth vector bundle homomorphism of constant 
rank $p$ (see, for instance, Theorem~10.34 in \cite{Lee}) 
\[
TM\longrightarrow\Lambda^{p-1}T^*M,
\qquad X\longmapsto\iota_X\omega.
\]
Hence, its orthogonal complement $\mathcal E_1$ 
is also smooth. 

To see that $\mathcal E_2$ is parallel, let 
$Y\in\Gamma(\mathcal E_2)$ and $X\in\Gamma(TM)$. 
Since $\omega$ is parallel, we have 
\[
0=\nabla_X(\iota_Y\omega)
=\iota_{\nabla_XY}\omega+\iota_Y(\nabla_X\omega)
=\iota_{\nabla_XY}\omega.
\]
Consequently, $\nabla_XY\in\Gamma(\mathcal E_2)$, 
which proves that $\mathcal E_2$ is parallel. 
Thus, its orthogonal complement $\mathcal E_1$ 
is also parallel. 
Furthermore, by \eqref{n5-form-shape} and 
\eqref{eq:kernel}, we have 
\[
\mathcal E_1(x)=E_{\delta_1}(x),
\qquad
\mathcal E_2(x)=E_{\delta_2}(x)
\]
at every point $x\in M_*$. 

By the de Rham decomposition theorem, 
the universal cover $\tilde M^n$ of $M^n$ 
is isometric to a Riemannian product 
$(N_1^p,g_1)\times(N_2^q,g_2)$, 
where both factors are complete and 
simply connected. Moreover, the universal 
covering map $\pi\colon\tilde M^n\to M^n$ 
satisfies 
$\pi_*(TN_i)=\mathcal E_i$, $i=1,2$. 
In particular, at every point lying over $M_*$, 
we have 
$\pi_*(TN_i)=E_{\delta_i}$, $i=1,2$. 

\noindent\emph{Case II. Suppose that $p=q$.}
In this case $n=2p$ and $p\geq3$. 
By \eqref{n5-form-shape} and Lemma 
\ref{lem:decomposition}, at every point $x\in M_*$ 
the unordered pair of principal spaces 
$
\{E_{\delta_1}(x),E_{\delta_2}(x)\}
$
is uniquely determined by $\omega(x)$. 

Let $\pi\colon\tilde M^n\to M^n$ denote the 
universal covering map, and equip $\tilde M^n$ 
with the pullback metric. Since $\pi$ is a local 
isometry and $\omega$ is parallel, the lifted form 
$\tilde\omega=\pi^*\omega$ is also parallel. 

Fix a point $\tilde x_0\in\pi^{-1}(M_*)$ and set 
$x_0=\pi(\tilde x_0)$. Consider the orthogonal 
decomposition $T_{\tilde x_0}\tilde M=V_1\oplus V_2$, 
where 
\[
V_i=(\pi_{*_{\tilde x_0}})^{-1}(E_{\delta_i}(x_0)),
\qquad i=1,2.
\]
Both subspaces have dimension $p$. 
Let $\{\tilde e_i\}_{i=1}^n$ be the orthonormal 
basis of $T_{\tilde x_0}\tilde M$ determined by 
$\pi_{*_{\tilde x_0}}\tilde e_i=e_i$, where 
$\{e_i\}_{i=1}^n$ is the orthonormal basis 
chosen so that \eqref{n5-form-shape} holds. 
This basis is adapted to the decomposition 
$V_1\oplus V_2$. Denoting its dual basis by 
$\{\tilde\omega_i\}_{i=1}^n$, we obtain 
from \eqref{n5-form-shape} that 
\[
\tilde\omega(\tilde x_0)
=a\,\tilde\omega_1\wedge\cdots\wedge\tilde\omega_p
+b\,\tilde\omega_{p+1}\wedge\cdots\wedge\tilde\omega_n.
\]

Let $\mathrm{Hol}_{\tilde x_0}(\tilde M)$ denote 
the holonomy group of $\tilde M^n$ at $\tilde x_0$. 
Since $\tilde\omega$ is parallel, every element 
$P\in\mathrm{Hol}_{\tilde x_0}(\tilde M)$ satisfies 
$P^*\tilde\omega(\tilde x_0)=\tilde\omega(\tilde x_0)$. 
The orthonormal basis $\{P(\tilde e_i)\}_{i=1}^n$ 
is adapted to the decomposition 
$P(V_1)\oplus P(V_2)$, and its dual basis 
$\{\theta_i\}_{i=1}^n$ is given by 
$\theta_i=\tilde\omega_i\circ P^{-1}$. 
Since $(P^{-1})^*$ also preserves 
$\tilde\omega(\tilde x_0)$, we obtain 
\[
\tilde\omega(\tilde x_0)
=a\,\theta_1\wedge\cdots\wedge\theta_p
+b\,\theta_{p+1}\wedge\cdots\wedge\theta_n.
\]
Hence, Lemma~\ref{lem:decomposition} yields 
$\{P(V_1),P(V_2)\}=\{V_1,V_2\}$. 
Thus, every element of the holonomy group either 
preserves each of the two subspaces or interchanges 
them.

Since $\tilde M^n$ is simply connected, its 
holonomy group coincides with its restricted 
holonomy group and is therefore connected. 
Consider the continuous map 
\[
\mathrm{Hol}_{\tilde x_0}(\tilde M)
\longrightarrow
\mathrm{Gr}_p(T_{\tilde x_0}\tilde M),
\qquad P\longmapsto P(V_1),
\]
where $\mathrm{Gr}_p(T_{\tilde x_0}\tilde M)$ denotes 
the Grassmannian of $p$-dimensional subspaces of 
$T_{\tilde x_0}\tilde M$. 
Since the image of this map is contained in the 
discrete set $\{V_1,V_2\}$ and contains $V_1$, 
connectedness implies that its image is $\{V_1\}$. 
Consequently, $P(V_i)=V_i$, $i=1,2$, 
for every $P\in\mathrm{Hol}_{\tilde x_0}(\tilde M)$. 

For each $\tilde y\in\tilde M^n$, define 
\[
\tilde{\mathcal E}_i(\tilde y)=P_\gamma(V_i),
\qquad i=1,2,
\]
where $P_\gamma$ denotes parallel transport along 
a piecewise smooth curve $\gamma$ joining 
$\tilde x_0$ to $\tilde y$. 

These definitions are independent of the choice 
of $\gamma$. Indeed, if $\gamma_1$ and $\gamma_2$ 
are two such curves, then 
$P_{\gamma_2}^{-1}\circ P_{\gamma_1}$ belongs to 
$\mathrm{Hol}_{\tilde x_0}(\tilde M)$ and hence 
preserves each $V_i$. Thus 
$P_{\gamma_1}(V_i)=P_{\gamma_2}(V_i)$, 
$ i=1,2$. 

The distributions $\tilde{\mathcal E}_1$ and 
$\tilde{\mathcal E}_2$ are smooth, as can be seen 
by parallel transporting a basis along radial 
geodesics in normal neighborhoods. Moreover, 
by construction, they are preserved by parallel 
transport along arbitrary curves and are therefore 
parallel. 

Since parallel transport is an isometry, we obtain 
the orthogonal decomposition 
$
T\tilde M=
\tilde{\mathcal E}_1\oplus\tilde{\mathcal E}_2
$ 
into parallel distributions of rank $p$. 
By the de Rham decomposition theorem, the complete, 
simply connected Riemannian manifold $\tilde M^n$ 
is isometric to a Riemannian product 
$
(N_1^p,g_1)\times(N_2^p,g_2)
$, 
where both factors are complete and simply connected, 
and $TN_i=\tilde{\mathcal E}_i$, $i=1,2$. 

Finally, fix an arbitrary point 
$\tilde y\in\pi^{-1}(M_*)$ and set $y=\pi(\tilde y)$. 
By parallel transporting the representation of 
$\tilde\omega(\tilde x_0)$ to $\tilde y$, we obtain 
a representation of $\tilde\omega(\tilde y)$ 
adapted to the orthogonal decomposition 
\[
T_{\tilde y}\tilde M=
\tilde{\mathcal E}_1(\tilde y)
\oplus\tilde{\mathcal E}_2(\tilde y).
\]
On the other hand, by \eqref{n5-form-shape}, 
$\tilde\omega(\tilde y)$ admits a representation 
adapted to the orthogonal decomposition 
\[
T_{\tilde y}\tilde M=
(\pi_{*_{\tilde y}})^{-1}(E_{\delta_1}(y))
\oplus
(\pi_{*_{\tilde y}})^{-1}(E_{\delta_2}(y)).
\]
Applying Lemma~\ref{lem:decomposition} once again, 
we conclude that 
\[
\left\{
\pi_{*_{\tilde y}}(\tilde{\mathcal E}_1(\tilde y)),
\pi_{*_{\tilde y}}(\tilde{\mathcal E}_2(\tilde y))
\right\}
=
\{E_{\delta_1}(y),E_{\delta_2}(y)\}.
\]
Consequently, at every point lying over $M_*$, 
and after a suitable labeling of the principal 
normals, we have 
$\pi_*(TN_i)=E_{\delta_i}$, $i=1,2$, 
and this completes the proof of the claim. 
\vspace{0.5ex}

Since $M^n$ has nonnegative curvature operator,
so does each factor of its universal cover.
It follows from \eqref{n5-curv-bound} in
Lemma~\ref{nr} that, at each point of the
universal cover lying over $M_*$, with the
principal normals labeled according to the factors,
\begin{equation}\label{n5-factor-curvature}
\mathcal R_{N_i}\geq(c+\|\delta_i\|^2)I,
\qquad i=1,2,
\end{equation}
on $\Lambda^2TN_i$. 

Suppose first that $c>0$. By \eqref{phi-ell}, $M_*=M^n$. 
Hence every factor of dimension at least two has curvature 
operator bounded below by $cI$. The Bonnet--Myers theorem 
implies that each such factor is compact. It is also irreducible, 
since a nontrivial Riemannian product has mixed planes of zero 
sectional curvature. By the theorem of B\"ohm and Wilking 
\cite{bohm}, each such factor of dimension at least three is 
diffeomorphic to a sphere, and the same conclusion holds in 
dimension two by the classification of surfaces. If $p=1$, 
then $N_1$ is isometric to $\R$. Recalling that $p=\ell$ and 
that $f$ is minimal and $S=nc$ when $k<\ell$, we obtain 
alternative~$(iii)(b)$. 

Suppose now that $c=0$. Since $f$ is not totally geodesic, 
it follows from \eqref{phi-ell} and \eqref{phi-k} that 
$p=\ell=k$. Assume first that $p<q$. 
At every point of $M_*$ we have $H>0$. 
By part $(ii)$ of Proposition~\ref{prop}, 
$\mathrm{Im}\,\a_f
=\spa\{\mathcal H_f\}$. 
Hence, the principal normals are of the form 
\[
\delta_1=\lambda\frac{\mathcal H_f}{H},
\qquad
\delta_2=\mu\frac{\mathcal H_f}{H},
\]
where $\lambda$ and $\mu$ are the eigenvalues 
of $A_{\mathcal H_f/H}$ of multiplicities 
$p$ and $q$, respectively. 

Since equality holds in \eqref{basineq1} for 
$A=A_{\mathcal H_f/H}$ and 
$\tr A_{\mathcal H_f/H}=nH>0$, part $(ii)(a)$ 
of Lemma~\ref{lem1} implies that $\lambda<\mu$. 

On the other hand, by \eqref{delta12}, we have 
$\lambda\mu=0$, whereas 
$p\lambda+q\mu=nH>0$. 
Consequently, $\lambda=0$ and $\mu>0$, and thus 
$\delta_1=0$, $\delta_2=\frac{n}{n-k}\mathcal H_f$. 
It follows that, at every point lying over $M_*$, 
\[
\pi_*(TN_1)=\mathcal D_f,\qquad
\pi_*(TN_2)=E_{\delta_2}.
\]
Since $n-k\geq2$, the second factor has positive curvature 
operator at some point by \eqref{n5-factor-curvature} and is 
therefore irreducible. The classification of the universal cover 
of a compact manifold with nonnegative curvature operator 
(Theorem~5 of \cite{chow}) and uniqueness of the de Rham 
decomposition imply that this factor is compact. No analogous 
conclusion is required for $N_1$. This proves alternative~$(iii)(a)$ 
when $p<q$. 

It remains to consider the case $p=q$. At every point 
of $M_*$, at least one of the two principal normals 
is nonzero. Hence, by \eqref{n5-factor-curvature}, 
at least one of the factors has positive curvature 
operator at some point. As above, this factor is 
irreducible and compact. Moreover, \eqref{delta12} 
implies that the two principal normals are orthogonal. 
This proves alternative~$(iii)(a)$. 

Finally, the classification of all compact irreducible de Rham 
factors follows from Theorem~5 of \cite{chow} and the theorem 
of B\"ohm and Wilking \cite{bohm}, with the two-dimensional case 
following from the classification of surfaces. This completes 
the proof. 
\end{proof}

\subsection{Proof of Corollaries~\ref{cor} and \ref{cor1}}

\begin{proof}[Proof of Corollary~\ref{cor}]
We define the function $\Ric_M^{\min}$ by
$$
\Ric_M^{\min}(x)=\min\left\{\Ric_M(X): X\in T_xM, \|X\|=1\right\},\qquad x\in M^n.
$$
Since $\B^{[1]}$ coincides with
the Ricci endomorphism, inequality \eqref{ineq4}
for $p=1$ reduces to the estimate due to Leung
\cite{leung92}, which at any point reads as 
\be\label{ineqr}
\Ric_M^{\min}
\geq \frac{n-1}{n}\big(n(H^2+c)-\frac{n(n-2)}{\sqrt{n(n-1)}}\, H\|\Phi\|-\|\Phi\|^2\big).
\ee
Our assumption implies that 
$$
\|\Phi\|^2\le a(n,1,H,c)-nH^2-\varepsilon^2,
$$ 
where $\varepsilon$ is a positive number. 
A direct computation shows that 
$$
a(n,1,H,c)=(r(n,1,H,c))^2+nH^2,
$$
where $r(n,1,H,c)$ is the nonnegative root of 
the polynomial
\[
P_{n,1,H,c}(t)=t^2+\frac{n(n-2)}{\sqrt{n(n-1)}}Ht-n(H^2+c).
\]
Hence, 
$$
\|\Phi\|^2\le (r(n,1,H,c))^2-\varepsilon^2,
$$
and thus
$$
n(H^2+c)-\frac{n(n-2)}{\sqrt{n(n-1)}}\, H\|\Phi\|-\|\Phi\|^2
\ge\varepsilon^2.
$$
Consequently, \eqref{ineqr} implies that the Ricci 
curvature of $M^n$ is bounded below by a positive 
constant. By the Bonner--Myers theorem, $M^n$ is 
compact with finite fundamental group. 

Clearly, the isometric immersion $\tilde f=f\circ\pi$ 
satisfies \eqref{1} strictly at every point for $k=1$, where 
$\pi\colon\tilde M^n\to M^n$ is the universal 
covering map. Since $\pi_1(M^n)$ is finite, 
the universal cover is compact. 

Suppose first that $n\geq5$. Applying 
Theorem~\ref{n5} with $k=1$ to both $f$ and 
$\tilde f$, we conclude that $M^n$ and 
$\tilde M^n$ are rational homology spheres. 
As $\pi$ is a finite covering, we have 
\[
\chi(\tilde M^n)=|\pi_1(M^n)|\chi(M^n),
\]
where $|\pi_1(M^n)|$ is the number of sheets 
of the covering. If $n$ is even, then 
$\chi(\tilde M^n)=\chi(M^n)=2$, and hence 
$\pi_1(M^n)$ is trivial. 

If $c=0$, then \eqref{1} coincides with the pinching 
condition studied in \cite{v6}. It follows from 
\cite[Theorem 1]{v6} that $M^n$ is diffeomorphic 
to a spherical space form. In particular, $M^n$ 
is diffeomorphic to $\Sf^n$ if $n$ is even. 

Finally, if $n=4$, the finiteness of the fundamental 
group of $M^n$, together with \cite[Theorem 2]{v6}, 
implies that $M^n$ is diffeomorphic to $\Sf^4$. 
\end{proof}

\begin{proof}[Proof of Corollary~\ref{cor1}] 
The result follows directly from Theorem~\ref{n5} 
and the inequality 
\[
a(n,k,H,c)\geq 2kc+\frac{n^2H^2}{n-k},
\]
in which equality holds if and only if $c=0$ 
or $k=n/2$. 
\end{proof}

\section{Examples and optimality of the pinching bound} 

In this section, we construct several families of 
submanifolds satisfying \eqref{1}, illustrating the 
range of geometric and topological configurations 
allowed by our results. We first present examples 
satisfying strict pinching. We then examine the 
equality case in space forms and in more general 
ambient manifolds, distinguishing between
non-totally geodesic and totally geodesic immersions. 
These examples establish the sharpness of the 
pinching bound for the vanishing of intermediate 
Betti numbers and demonstrate that our rigidity
conclusions cannot, in general, be strengthened 
to extrinsic rigidity statements. Throughout this 
section, $n\geq4$ and $1\leq k\leq n/2$.

\subsection{Examples satisfying strict pinching}

There are many compact hypersurfaces in Euclidean space that 
satisfy \eqref{1} and are diffeomorphic to spheres. Indeed, let 
$f\colon M^n\to\R^{n+1}$, $n\geq4$, be an ovaloid with 
principal curvatures $0<\lambda_1\leq\cdots\leq\lambda_n$. 
Recall that 
\[
a(n,k,H,0)=\frac{n^2H^2}{n-k}.
\]
It follows from the inequalities $S\leq n\lambda_n^2$ and 
$H\geq\lambda_1$ that, if 
\begin{equation}\label{lambda2}
\max_M\lambda_n\leq
\left(\frac{n}{n-k}\right)^{1/2}\min_M\lambda_1,
\end{equation}
then $f$ satisfies \eqref{1} at every point for $c=0$. 
If \eqref{lambda2} holds strictly, then so does \eqref{1}. 
By Hadamard's classical theorem, every ovaloid in 
$\R^{n+1}$ is diffeomorphic to $\Sf^n$. 

A large class of ellipsoids provides concrete examples 
satisfying \eqref{lambda2}. Consider the ellipsoid in 
$\R^{n+1}$ defined by 
\[
\frac{x_1^2}{a_1^2}+\cdots+
\frac{x_{n+1}^2}{a_{n+1}^2}=1,
\]
where $0<a_1\leq\cdots\leq a_{n+1}$. A straightforward 
computation shows that the global minimum and maximum 
of its principal curvatures are $a_1/a_{n+1}^2$ and 
$a_{n+1}/a_1^2$, respectively. Hence, \eqref{lambda2} 
holds provided that 
\[
a_{n+1}\leq a_1\left(\frac{n}{n-k}\right)^{1/6}.
\]
Choosing the semiaxes so that this inequality is strict yields 
numerous geometrically distinct hypersurfaces satisfying the 
strict counterpart of \eqref{1}. Moreover, by compactness, 
strict pinching is preserved under sufficiently small 
$C^2$ perturbations of these immersions when the 
domain is equipped with the induced metric.

\subsection{Equality cases in space forms}

\begin{example}[Products of spheres in a round sphere] 
\emph{
Consider the standard isometric embedding 
\[
\Sf^k(r)\times\Sf^{n-k}(\sqrt{R^2-r^2})
\hookrightarrow\Sf^{n+1}(R),\qquad 0<r<R,
\]
where $1\leq k\leq n/2$. This embedding satisfies \eqref{1} 
with equality for $c=1/R^2$ if and only if 
$n=2k$ or $r\geq R\sqrt{k/n}$. 
In all other cases, one has $S>a(n,k,H,1/R^2)$ (see \cite{V2}). 
}

\emph{
For $n\geq5$, the embeddings attaining equality realize the 
configurations described in alternative~$(iii)(b)$ of 
Theorem~\ref{n5}. 
}

\emph{
In particular, at $r=R\sqrt{k/n}$ the product of spheres is 
minimal and satisfies $S=nc$. More generally, replacing $k$ by 
any integer $1\leq\ell\leq n/2$ in this minimal construction 
produces equality in \eqref{1} for every admissible $k$, since 
$a(n,k,0,c)=nc$ is independent of $k$. 
}
\end{example}

\subsection{Totally geodesic equality cases}

\begin{example}[Manifolds with nonnegative curvature operator]
\emph{
Let $M^n$ be a compact Riemannian manifold with nonnegative 
curvature operator, and let $\bar M^{n+m}=M^n\times N^m$ be its 
Riemannian product with an arbitrary Riemannian manifold $N^m$ 
having nonnegative curvature operator. For any fixed point 
$x_0\in N^m$, the inclusion 
\[
f\colon M^n\to\bar M^{n+m},\qquad f(x)=(x,x_0),
\]
is totally geodesic. Hence, \eqref{1} is satisfied with equality 
for $c=0$.
}

\emph{
Thus, every compact Riemannian manifold with nonnegative 
curvature operator can be realized as a totally geodesic 
submanifold satisfying \eqref{1} with equality. This 
construction illustrates the range of intrinsic geometries 
compatible with the totally 
geodesic equality case. 
}
\end{example}

\begin{example}[Totally geodesic submanifolds of 
symmetric spaces of compact type]
\emph{
Every compact totally geodesic submanifold of a 
symmetric space of compact type satisfies \eqref{1} 
with equality for $c=0$. The classification of totally 
geodesic submanifolds of symmetric spaces is a 
classical problem in submanifold geometry. Complete 
classifications are known for simply connected irreducible 
symmetric spaces of compact type of rank one and two, through 
the work of Wolf \cite{Wolf}, Chen and Nagano \cite{CN1,CN2}, 
and Klein \cite{Klein1,Klein2,Klein3,Klein4}. The classification 
has also been established for products of rank-one symmetric 
spaces \cite{RV}. More recently, Kollross and Rodr\'iguez-V\'azquez 
\cite{KRV} classified maximal totally geodesic submanifolds of 
exceptional symmetric spaces. Nevertheless, the classification 
problem remains open in full generality. 
}
\end{example}


\begin{example}[Totally geodesic submanifolds of flat manifolds]
\emph{
Every compact, totally geodesic submanifold 
of a flat Riemannian manifold satisfies \eqref{1} with equality 
for $c=0$ and has infinite fundamental group. 
}

\emph{
Recall that every compact flat Riemannian manifold is isometric 
to a quotient $\R^{n+m}/\Gamma$, where $\Gamma$ is a Bieberbach 
group (see \cite{W}). Let $M^n$ be a connected, compact, embedded 
totally geodesic submanifold of $\R^{n+m}/\Gamma$. 
Each connected component of its inverse image under the universal 
covering map is an affine subspace $A\subset\R^{n+m}$ whose 
stabilizer 
\[
\Gamma_A=\{\gamma\in\Gamma:\gamma(A)=A\}
\]
acts cocompactly on $A$. Consequently, $M^n$ is isometric to 
the compact flat manifold $A/\Gamma_A$. 
}
\end{example}

\subsection{Non-totally geodesic equality cases beyond space forms}

The following proposition illustrates the flexibility of the 
geometry of the factors in the equality case when $c=0$. 

\begin{proposition}\label{ex}
Let $N^k$ be a compact Riemannian manifold with nonnegative 
curvature operator, where $n\geq4$ and $1\leq k\leq n/2$. 
Let $j\colon\Sf^{n-k}(r)\to\R^{n-k+1}$ be the standard 
umbilical inclusion. Then the product immersion 
\[
f=\mathrm{Id}_N\times j\colon
N^k\times\Sf^{n-k}(r)\to N^k\times\R^{n-k+1}
\]
satisfies \eqref{1} with equality for $c=0$. Moreover, $f$ 
admits a principal normal $\delta$ of multiplicity $n-k$ such that 
\[
\mathcal D_f=TN,\qquad
E_\delta=T\Sf^{n-k}(r),\qquad
\delta=\frac{n}{n-k}\mathcal H_f.
\]
\end{proposition}
\begin{proof}
The ambient manifold has nonnegative curvature operator. 
The squared norm of the second fundamental form and the 
squared mean curvature of $f$ satisfy 
\[
S_f=\frac{n-k}{r^2},\qquad
n^2H_f^2=\frac{(n-k)^2}{r^2}.
\]
Consequently, 
\[
S_f=\frac{n^2H_f^2}{n-k}=a(n,k,H_f,0),
\]
so equality holds in \eqref{1}. The remaining assertions 
follow from the fact that the second fundamental form 
vanishes whenever one of its arguments is tangent 
to $N$, whereas its restriction to the tangent bundle 
of the spherical factor is given by the 
metric times the nonzero principal normal $\delta$. 
\end{proof}

In particular, choosing $N^k$ diffeomorphic to $\Sf^k$ and 
endowed with a metric of nonnegative curvature operator yields 
examples diffeomorphic to $\Sf^k\times\Sf^{n-k}$. For $k\geq2$, 
we may take on $N^k$ the metric induced by any ovaloid in 
$\R^{k+1}$, since the eigenvalues of its curvature operator are 
the products $\lambda_i\lambda_j$, $1\leq i<j\leq k$, 
of its positive principal curvatures. 
For $k=1$, the length of the circle may be chosen arbitrarily. 
Thus, even with $r$ fixed, the geometry of the first factor is 
not determined by the pinching condition. 

\begin{example}[Products with flat tori]
\emph{
Taking $N^k=\mathbb T^k$ in Proposition~\ref{ex}, where 
$\mathbb T^k$ is a flat $k$-torus, we obtain the product immersion 
\[
f=\mathrm{Id}_{\mathbb T^k}\times j\colon
\mathbb T^k\times\Sf^{n-k}(r)
\to\mathbb T^k\times\R^{n-k+1},
\]
which satisfies \eqref{1} with equality for $c=0$. For $n\geq5$, 
this immersion realizes the configuration described in 
alternative~$(iii)(a)$ of Theorem~\ref{n5}. Its universal cover 
is isometric to $\R^k\times\Sf^{n-k}(r)$. 
}
\end{example}

\subsection{Sharpness of the pinching bound}

The examples above establish the pointwise optimality of the 
function $a(n,k,H,c)$ for the vanishing of the Betti numbers in 
the range $k\leq i\leq n-k$ under strict pinching. Indeed, fix 
$n\geq4$, $1\leq k\leq n/2$, and prescribed constants 
$H_0,c\geq0$.

If $c>0$, take $R=1/\sqrt{c}$ in the example of products 
of spheres in a round sphere. On the interval 
$R\sqrt{k/n}\leq r<R$, the mean curvature is given by 
\[
H(r)=\frac{1}{nR}\Big(
\frac{(n-k)r}{\sqrt{R^2-r^2}}
-\frac{k\sqrt{R^2-r^2}}{r}\Big).
\]
This continuous function vanishes at $r=R\sqrt{k/n}$ 
and tends to infinity as $r$ tends to $R$. Hence, there 
is a product of spheres with constant mean curvature 
$H_0$ satisfying \eqref{1} with equality and having 
positive $k$-th Betti number. 

If $c=0$ and $H_0>0$, take $N^k=\mathbb T^k$ and 
$r=(n-k)/(nH_0)$ in Proposition~\ref{ex}. If $c=H_0=0$, 
take the totally geodesic inclusion of a flat $n$-torus as a 
factor of $\mathbb T^n\times\R$. In either case, equality holds 
in \eqref{1}, the mean curvature is identically $H_0$, and the 
$k$-th Betti number is positive. 

Consequently, any function of $n,k,H,c$ that exceeds 
$a(n,k,H,c)$ at even one admissible choice of these parameters 
cannot serve as a universal upper bound on $S$ ensuring the 
vanishing of the Betti numbers in the range $k\leq i\leq n-k$ 
under strict pinching, in the ambient setting considered here. 
This establishes the claimed optimality.

\noindent Theodoros Vlachos\\
University of Ioannina \\
Department of Mathematics\\
45110 Ioannina -- Greece\\
e-mail: tvlachos@uoi.gr

\end{document}